\documentclass{siamltex}
\usepackage{amsmath,amsfonts,amssymb,mathtools}
\usepackage{url}
\usepackage{latexsym}
\usepackage{hyperref}
\usepackage{enumitem}
\usepackage{geometry}
\usepackage{algorithm}
\usepackage{algpseudocode}
\usepackage{graphicx}
\usepackage{caption}
\usepackage{subcaption}
\usepackage{xcolor}

\newtheorem{remark}{Remark}[section]

\newcommand{\R}{\mathbb{R}}
\newcommand{\T}{\mathbb{T}}
\newcommand{\Td}{{\mathbb{T}^d}}
\newcommand{\Z}{\mathbb{Z}}
\newcommand{\Ss}{\mathbb{S}^m}
\newcommand{\norm}[1]{\left\|#1\right\|}

\newcommand{\FLhalf}{(-\Delta)^{\frac12}}
\newcommand{\FLquarter}{(-\Delta)^{\frac14}}
\newcommand{\Lip}{{C^{0,1}}}

\title{Numerical analysis of a Fourier-spectral \\ thresholding scheme
       for the Half-Harmonic Map Heat Flow}
\author{Kilian Koch\thanks{Corresponding author.
  Lehrstuhl f\"ur Angewandte Analysis, RWTH Aachen University,
  Kreuzherrenstr.~2, 52062 Aachen, Germany.
  Email: \texttt{koch@math1.rwth-aachen.de}.
  Phone: +49\,241\,80-94586.}
\and
Christof Melcher\thanks{Lehrstuhl f\"ur Angewandte Analysis,
  RWTH Aachen University,
  Kreuzherrenstr.~2, 52062 Aachen, Germany.
  Email: \texttt{melcher@math1.rwth-aachen.de}.
  Phone: +49\,241\,80-94585.}
\and
Nam Anh Nguyen\thanks{Institut f\"ur Geometrie und Praktische Mathematik (IGPM),
  RWTH Aachen University,
  Im S\"usterfeld~2, 52072 Aachen, Germany.
  Email: \texttt{nguyen@igpm.rwth-aachen.de}.
  Phone: +49\,241\,80-94870.}
\and
Arnold Reusken\thanks{Institut f\"ur Geometrie und Praktische Mathematik (IGPM),
  RWTH Aachen University,
  Im S\"usterfeld~2, 52072 Aachen, Germany.
  Email: \texttt{reusken@igpm.rwth-aachen.de}.
  Phone: +49\,241\,80-97972.}
}
\date{April 8, 2026}

\begin{document}

\maketitle

\begin{abstract}
  We study a thresholding scheme of Merriman--Bence--Osher type for the
  half-harmonic map heat flow from the flat torus $\Td$ into the unit sphere
  $\Ss$. For $d=1$ this flow, also called the Plateau flow, is a nonlocal,
  conformally invariant analogue of the Plateau problem. Whether it develops
  singularities in finite time is open. Each time step of the scheme consists of
  an exact time step (of size $h$) of the fractional heat equation, i.e.\ convolution with the
  periodic heat kernel, followed by pointwise normalization. 
  Based on FFT this scheme allows an extremely efficient implementation.
The main topic of this paper is a detailed stability and error analysis of this method.
  For the semi-discrete scheme we prove 
stability  in the Lipschitz
  seminorm and first-order in $h$ convergence in $L^2$. The time discretization is 
  combined with a Fourier--Galerkin discretization in space. For this fully discrete scheme we prove stability and an error
  bound of order $h+N^{-(p-1)}$, where $N$ is the maximal frequency in the discrete Fourier space and $p \geq 2$ relates to the smoothness of the solution $u$. For proving this error bound we need  the condition $N\gtrsim|\ln h|/h$ to be satisfied.  
  We discuss  the role of this condition in our analysis. 
Numerical experiments confirm first-order convergence in time and
  exponential convergence in space (for sufficiently smooth solutions).
\end{abstract}



\bigskip
\section{Introduction}
\label{sec:intro}

Harmonic map heat flows, the $L^2$-gradient flows of the Dirichlet energy for
manifold-valued maps \cite{ES64}, are prototypes of nonlinear parabolic problems
with a pointwise constraint. They arise in ferromagnetism, liquid crystals and
image processing. Replacing the Laplacian by the fractional Laplacian gives
fractional harmonic map heat flows, which model long-range interactions, e.g.\
in anomalous diffusion, topological defects and quantum spin chains. In this
paper we propose and analyze a simple and efficient scheme for the
most prominent case, the half-harmonic map heat flow.

Let $\Td=\R^d/(2\pi\Z)^d$ be the flat torus and $\Ss\subset\R^{m+1}$ the unit
sphere. For maps $u\colon\Td\to\Ss$ we consider the $L^2$-gradient flow of the
half-Dirichlet energy
\begin{equation}\label{eq:halfdirichlet}
  E(u) = \tfrac12\int_{\Td}|\FLquarter u|^2\,dx
       = \tfrac12\int_{\Td} \langle \FLhalf u, u \rangle \,dx,
\end{equation}
where $(-\Delta)^{\frac{s}{2}}$ is defined through its Fourier symbol $|k|^s$,
$k\in\Z^d$. Identifying $u$ with its $2\pi$-periodic extension, the energy can
equivalently be written as
\[
  E(u) = \tfrac{c_d}{4}\int_{\Td}\int_{\R^d}
  \frac{|u(x)-u(y)|^2}{|x-y|^{d+1}}\,dy\,dx,
  \qquad c_d = \Gamma\big(\tfrac{d+1}{2}\big)\big/\pi^{(d+1)/2},
\]
which exhibits its nonlocal character. The resulting half-harmonic map heat
flow reads
\begin{equation}\label{eq:HHMHF}
  \partial_t u + \FLhalf u \perp T_u\Ss
\end{equation}
in $\Td\times(0,T)$, or,
equivalently, $\partial_t u + \FLhalf u = \lambda(u)\,u$, with the Lagrange multiplier
$\lambda(u)=\langle\FLhalf u,u\rangle \ge 0$. Owing to the constraint $|u|=1$, the Lagrange multiplier
is a quadratic but nonlocal energy
density, the counterpart of $|\nabla u|^2$ in the classical equation
$\partial_t u-\Delta u=|\nabla u|^2u$; see \cite{KMS26} and the references
therein.

For $d=1$ the problem has a distinguished geometric meaning, which makes the
torus the canonical domain. Since $\T^1=\mathbb{S}^1=\partial\mathbb{D}$, $E(u)$
is, up to a constant, the Dirichlet energy of the harmonic extension of $u$ to
the disc. Critical points thus correspond to disc-type minimal surfaces meeting
$\Ss$ orthogonally along their boundary, and \eqref{eq:HHMHF} is a nonlocal
analogue of the Plateau problem, the \emph{Plateau flow} \cite{Str24}. This case
is critical: $E$ is conformally invariant, as is the Dirichlet energy on
surfaces. The analytical picture parallels Struwe's theory of the harmonic map
heat flow from surfaces. Energy-decreasing weak solutions that 
are smooth away from finitely many singular times, at which energy may
concentrate exist \cite{Wettstein2023, Str24}. Uniqueness has been shown to hold
in this class \cite{Wri}. Whether singularities form in finite time is open, even for the
target $\mathbb{S}^1$; Sire, Wei and Zheng \cite{SWZ21} constructed
infinite-time blow-up and conjectured that finite-time blow-up does not occur.
Reliable numerical methods are thus of interest also as a tool for exploring
the singularity question.

For $d\ge2$ the problem is energy-supercritical, and
the periodic setting avoids the ambiguity of $\FLhalf$ on bounded domains.
Existence of weak solutions in higher dimension has been addressed in \cite{SSW17, KMS26}. 
Local and small data global well-posedness in critical spaces has been addressed in \cite{MeSa17,KoMe25}.
Moreover, energy-dissipating weak solutions coincide with the strong solution as long as the latter exists
\cite{KMS26}.  

We address numerical simulation aspects related to the half-harmonic map heat flow. 
There is extensive literature on numerical methods for approximation of the linear nonlocal fractional Laplacian for simulation of diffusion processes. We refer to \cite{BonitoOverview,Acosta2019,Acosta2017,Hofreither2020} and the references therein. In the classical harmonic map heat flow  and the related Landau-Lifshitz-Gilbert (LLG) equation, the standard (local) Laplacian is combined with the nonlinear pointwise unit length constraint. In the literature one finds many papers that introduce and analyze different numerical techniques for treating the constraint \cite{prohl2001,BarPro06,BartelsProhl2007, Gui22,RongSun2021,Alouges2008FEMLL,AlougesJaisson06,KovacsLuebich,ABRW25}. Established methods
are based on finite element discretization and treatment of the constraint by tangent-plane or projection techniques. For an overview and comparison of a few prototype methods we refer to \cite{NguyenReusken}. 

In the half-harmonic map heat flow equation \eqref{eq:HHMHF}, a linear
but nonlocal
operator, the fractional Laplacian, is combined with a nonlinear but
local constraint,
the pointwise unit-length condition. The former is diagonal in Fourier
space, whereas
the latter acts pointwise in physical space. Very few papers treat
numerical methods
for fractional harmonic map heat flow problems. In fact, to the best
of our knowledge,
\cite{ABS23,KMS26} are the only papers in which the stability and
convergence of
numerical methods for fractional harmonic map heat flow are rigorously
analyzed. In
\cite{ABS23}, a finite element method for both fractional harmonic
maps and fractional
harmonic map heat flows on bounded Lipschitz domains in $\mathbb{R}^d$
with Dirichlet
boundary conditions is introduced and analyzed. The singular integral
representing the
fractional Laplacian is approximated using techniques from
\cite{Acosta2017}.
The unit-length constraint is handled by constructing a discrete
tangent space that
satisfies the orthogonality condition at each mesh point. The authors
derive stability
and convergence results for this method. These convergence results are
qualitative
and do not yield convergence rates. 
\\
In the recent work \cite{KMS26} an alternative approach is studied, based on 
thresholding, or diffusion-generated motion, in the spirit of
Merriman--Bence--Osher \cite{MBO1992}.  Such
schemes alternate a linear diffusion step with a pointwise projection and have
been developed for mean curvature flow and multiphase problems
\cite{EsedogluOtto2015,LauxOt} and for target-valued maps \cite{OsWa20,LauxYip2019}. With time step $h>0$ and the
periodic heat kernel $p_h$ of the semigroup $e^{-h\FLhalf}$, cf.\
\eqref{eq:heat} below, the diffusion step, given by $p_h * u^n$,  is exact.  The thresholding scheme for  \eqref{eq:HHMHF} reads
\[
  u^{n+1} = \frac{p_h * u^n}{|p_h * u^n|}.
\]
The  periodic setting allows the use of  FFT for a very efficient implementation of the convolution $p_h * u^n$. 
In the algorithm that is implemented the normalization step in the denominator is done pointwise at each interpolation point used in the FFT. The resulting method is extremely efficient. In particular it requires neither the evaluation of the nonlinearity nor the solution of a
linear or nonlinear system. In \cite{KMS26} it was shown, via a minimizing
movement interpretation \cite{LauxOt,LauxYip2019}, that the scheme subconverges to an
energy-dissipating weak solution. Like most convergence results for
thresholding schemes, this result is qualitative and gives no rates.

The present paper provides a quantitative stability and error analysis of the
semi-discrete and fully discrete scheme, together with numerical experiments.
Our main contributions are the following.
\begin{itemize}
  \item A sharp pointwise estimate for the deviation of $|p_h*u|$ from the
  unit length constraint in terms of $h$ and the Lipschitz seminorm of $u$
  (Lemma~\ref{lemest1dkernel}). It yields stability of the
  semi-discrete scheme in the Lipschitz seminorm (Theorem~\ref{thmstability}).
  The stability holds on a time interval restricted by the Lipschitz norm of
  the initial data, consistent with the possible formation of singularities.
  \item First-order convergence in $L^2$ of the semi-discrete scheme for
  sufficiently smooth solutions (Theorem~\ref{Thmconvergence}).
  \item For a Fourier--Galerkin discretization in space, stability and an
  error bound of order $h+N^{-(p-1)}$ (Theorems~\ref{thmstabilitydiscrete}
  and~\ref{Thmconvergencediscrete}), under the condition $N\gtrsim|\ln h|/h$. The power $p \geq 2$ relates to the smoothness of the solution $u$. The condition on the relation between $N$ and $h$
  is needed to guarantee positivity of the projected (onto the discrete Fourier space) kernel, denoted by $p_{h,N}$. We show that this
  condition for positivity is sharp.  We discuss this condition and in particular explain in which sense it cannot be dispensed with in our
  stability analysis (Section~\ref{secCondition}).
  \item Numerical experiments for an FFT-based implementation that confirm
  first-order convergence in $h$, exponential convergence in the spatial
  resolution (for sufficiently smooth solutions $u$) and energy decay (Section~\ref{sec:numerics}). Reference
  solutions are computed by an independent spectral tangent-plane method,
  outlined in the Appendix.
\end{itemize}
We note that both for the analysis and the efficiency of the algorithm it is essential that we consider the  periodic setting. For similar half-harmonic map heat flow problems on bounded domains with a Dirichlet type boundary condition one cannot use the Fourier-Galerkin discretization. An accurate evaluation of an (implicit) Euler time step of a fractional Laplacian heat diffusion operator (which replaces $p_h\ast u^n$) then  has a much higher computational complexity. Furthermore it is known that solutions to such a Dirichlet problem  exhibit an algebraic boundary singularity regardless of the domain regularity. This deteriorates the global regularity of solutions which has essential consequences for spatial discretizations  such as finite element methods \cite{NochettoEtal2021}.

 \section{The partial differential equations}
\label{AR}

The half-Laplacian $(-\Delta)^{\frac12}$ that we use is defined via Fourier multipliers $|k|$ with $k \in \Bbb{Z}^d$. 
For solving the half-harmonic map heat flow problem on $\T^d$
\begin{equation} \label{eq:harmonic}
 \partial_t u + (-\Delta)^{\frac12} u
  \;= \langle (-\Delta)^{\frac12} u, u \rangle u
  \quad \text{on } [0,T] \times \T^d,
  \quad u(0,\cdot) = u_0,
\end{equation}
with solution $u: [0,T] \times \T^d \to {\Ss} \subset \R^{m+1}$,  we use the thresholding approach, in which a time step of the fractional heat equation 
\begin{equation}\label{eq:heat}
  \partial_t u + (-\Delta)^{\frac12} u
  \;=0
  \quad \text{on } [0,T] \times \T^d,
  \quad u(0,\cdot) = u_0,
\end{equation}
is combined with a pointwise projection step, resulting in the thresholding scheme, cf. \eqref{thresholding} below.  We use $2 \pi$ periodicity $ \T^d=[-\pi,\pi)^d$ and functions defined on $\T^d$ are periodically extended $v(x)=v(x+  2 \pi k)$, $x \in \T^d, \, k \in \Z^d$. We assume $ u_0 :\R^d \to {\Ss}$ smooth and $2 \pi$ periodic. Below, by $|\cdot|=\langle \cdot, \cdot \rangle^\frac12$ we denote the Euclidean norm in $\R^d$ or $\R^{m+1}$. 
The solution of \eqref{eq:heat} is given by 
\begin{equation} \label{heatsolution}
     \begin{split}
      u(t,x)&= (p_t \ast u_0)(x)= \int_{\T^d} p_t(y) u_0(x-y)\, dy =\int_\Td p_t(x-y) u_0(y)\, dy , \\
        p_t(x)& =(2 \pi)^{-d}\sum_{k \in \Z^d} e^{-t |k|} e^{i k \cdot x}=c_d \sum_{ k \in \Z^d}\frac{t}{(|x+2 k \pi|^2 +t^2)^{\frac{d+1}{2}}},  \quad c_d= \frac{\Gamma(\frac{d+1}{2})}{\pi^{(d+1)/2}}.
     \end{split}
\end{equation}
Note that we use a scaling such that $\int_\Td p_t(y)\, dy=1$ holds. 
Here and in the remainder integrals (and thus also convolutions) are always taken componentwise.
\begin{remark} \label{rem1D1}
 \rm For the spatially one-dimensional case $d=1$ we have
 \begin{equation} \label{1dkernel}
   2 \pi p_t(x)=1+2 \sum_{k=1}^\infty e^{-t k} \cos (k x)= \frac{1-e^{-2t}}{1+e^{-2 t} - 2 e^{-t} \cos x}=\frac{(1+e^{-t})(1-e^{-t})}{(1-e^{-t})^2+ 4 e^{-t}\sin^2(\tfrac12 x)} .  
 \end{equation}
\end{remark}
For $v \in \R^{m+1} \setminus \{0\}$ we define the normalization $\Pi(v):=\frac{v}{|v|}$. The Fr\'echet derivative of $\Pi$ is given by
\begin{equation} \label{DPi}
  D\Pi(v)(w)=\frac{1}{|v|}\left(w-\frac{\langle v, w\rangle}{|v|^2} v\right).
\end{equation}
Hence, if $|v|=1$ we have $ D\Pi(v)(w)=w-\langle v, w\rangle v$ and the  half-harmonic map heat flow equation  \eqref{eq:harmonic}  can be represented as
\begin{equation} \label{eq:harmonic2}
  \partial_t u= -D\Pi(u)\big((-\Delta)^{\frac12}u\big). 
\end{equation}
In the following lemma we show how the operator on the right handside in \eqref{eq:harmonic2} can be approximated using the heat kernel $p_h$, with a sufficiently small step size $h$. This result motivates our discretization scheme and is used in the convergence analysis of the scheme. \begin{lemma} \label{lemmApprox}
For given $v \in C^2 (\T^d; {\Ss})$ and 
$h_0 >0$ sufficiently small the following holds:
\begin{equation} \label{approxResult} \begin{split}
 -D\Pi(v)\big((-\Delta)^{\frac12}v\big) & = \tfrac{1}{h}\big(\Pi(p_h \ast v)- v\big) + E_v(h), \\
 \quad \text{with} ~~\|E_v(h)\|_{L^2} & \leq c h, \qquad \text{for all}~~h \in (0,h_0].
\end{split} \end{equation}
The constant $c$  depends on $v$ and is independent of $h$. 
\end{lemma}
\begin{proof}
Take $v \in C^2 (\T^d; {\Ss})$ and $h \in (0,1]$.
 Below use constants $c$ that depend on smoothness properties of $v$. 
  Since $\partial_h(p_h * v) = -(-\Delta)^{1/2}(p_h * v)$
  and $\partial_h^2(p_h * v) = (-\Delta)(p_h * v)$, a
  Taylor expansion in $h$ gives
\[
 p_h\ast v-v=-h(-\Delta)^{1/2}v+\int_0^h (h-s)\,p_s\ast(-\Delta)v\,ds.
\]
Using $h-s\le h$ and $\|p_s \ast w\|_{L^2} \leq \|w\|_{L^2}$ yields
\begin{equation} \label{E1} \begin{split} 
 \|p_h \ast v -v + h(-\Delta)^{1/2}v \|_{L^2} = \Big\|\int_0^h (h-s)\,p_s\ast(-\Delta)v\,ds\Big\|_{L^2}\le h^2\,\|\Delta v\|_{L^2} = ch^2.
 \end{split} \end{equation}
Due to $\partial_s(p_s\ast w)=-p_s\ast(-\Delta)^{1/2}w$ we have
\[
 p_h \ast v -v  = \int_0^h \partial_s(p_s\ast v) \, ds =-\int_0^h p_s\ast(-\Delta)^{1/2}v\,ds,
\]
and with Young's inequality  and $\|p_s\|_{L^1}=1$ we obtain
\begin{equation} \label{E1A}
 \|p_h \ast v-v \|_{L^\infty}\le h\|(-\Delta)^{1/2}v\|_{L^\infty} \leq c h. 
\end{equation}
  Hence, for $h$ sufficiently small  every vector on the segment between $v$ and $p_h \ast v$
  has modulus at least $\tfrac{1}{2}$ and thus lies in the domain
 of $\Pi$ and the Taylor expansion is applicable. Using $\Pi(v)=v$ we obtain 
  \begin{equation} \label{E2}
    \Pi(p_h\ast v)
    = v
    + D\Pi(v)\big(p_h\ast v - v\big)
    + \tfrac{1}{2}\,D^2\Pi(\zeta)\big(p_h\ast v - v,\, p_h \ast v - v\big),
  \end{equation}
  where $\zeta$ lies on the segment between $v$ and $p_h\ast v$.
Since $|D^2\Pi(\zeta)(w,w)| \leq C\,|w|^2$ for $|\zeta| \geq \tfrac12$ we obtain, using \eqref{E1A}:
  \begin{equation} \label{E2A}
    \bigl\|D^2\Pi(\zeta)\big(p_h\ast v - v,\, p_h\ast v - v\big)\bigr\|_{L^2}
    \leq c\,\|p_h \ast v - v\|_{L^4}^2
    \leq\ c h^2.
  \end{equation} 
  From $D\Pi(v)(w)=w - \langle v,w\rangle v$ and regularity of  $v$ it follows that
  \[
    \|D\Pi(v)(w)-D\Pi(v)(z)\|_{L^2} \leq c \|w-z\|_{L^2}.
  \]
Combining the latter with \eqref{E1} yields (for $h$ suffiently small)
\[
  \|-D\Pi(v)\big((-\Delta)^\frac12 v\big)-\tfrac{1}{h}D\Pi(v)(p_h \ast v-v)\|_{L^2} \leq c h.
\]
From \eqref{E2} and \eqref{E2A} we obtain
\[
 \| \tfrac{1}{h}D\Pi(v)(p_h \ast v-v) - \tfrac{1}{h} \big(\Pi(p_h \ast v) - v \big)\|_{L^2} \leq ch.
\]
A triangle inequality completes the proof. 
\end{proof}

\section{Semi-discrete thresholding scheme}
For $u: [0,T] \times \T^d \to {\Ss}$ that solves \eqref{eq:harmonic2} we obtain (assuming sufficient regularity of the solution) using  Lemma~\ref{lemmApprox} with $v=u(t_n, \cdot)=:u(t_n)$:
\[
  \frac{u(t_n+h)-u(t_n)}{h} = -D\Pi\big(u(t_n)\big)\big((-\Delta)^{\frac12}u(t_n)\big)  + \mathcal{O}(h) = \tfrac{1}{h}\big(\Pi(p_h \ast u(t_n))- u(t_n)\big) +\mathcal{O}(h),
\]
and thus
\[ 
 u(t_n+h)=\Pi\big(p_h \ast u(t_n)\big) +\mathcal{O}(h^2).
\]
This motivates the following discrete time stepping scheme. For a given time step $h>0$, with $Mh=T$ and $u^0=u_0$,  we define the semi-discrete iteration (thresholding scheme):
\begin{equation} \label{thresholding}
  u^{n+1}(x)= \Pi\big((p_h\ast u^n)(x)\big)=\frac{ (p_h\ast u^n)(x)}{|(p_h\ast u^n)(x)|}, \quad x \in \Td, ~ 0 \leq n\leq M-1.
\end{equation}
For the normalization operator $\Pi$ used in \eqref{thresholding} we have the following bound for the Lipschitz norm. 
\begin{lemma}\label{lemPi}
  For $v, w \in \R^{m+1} \setminus \{0\}$,
  \begin{equation}\label{eq:lip-pi}
    |\Pi(v) - \Pi(w)|^2
    \;=\; \frac{|v-w|^2 - (|v|-|w|)^2}{|v|\,|w|}.
  \end{equation}
  In particular,
  \[
    |\Pi(v) - \Pi(w)|
    \;\leq\; \frac{|v-w|}{\sqrt{|v|\,|w|}}
    \;\leq\; \frac{|v-w|}{\min(|v|,|w|)}.
  \]
\end{lemma}
\begin{proof}
  Expanding $|\Pi(v)-\Pi(w)|^2 = 2 - 2\,\frac{v \cdot w}{|v||w|}$
  and using $v \cdot w = \tfrac{1}{2}(|v|^2 + |w|^2 - |v-w|^2)$,
  the numerator becomes
  $2|v||w| - |v|^2 - |w|^2 + |v-w|^2 = |v-w|^2 - (|v|-|w|)^2$.
  The inequalities follow from $(|v|-|w|)^2 \geq 0$
  and $\sqrt{|v|\,|w|} \geq \min(|v|,|w|)$.
\end{proof}
\ \\[1ex]
In the analysis below, for $v:\Td \to \R^{m+1}$, we use the Lipschitz seminorm
\begin{equation} \label{smoothness}
 \|v\|_{\Lip}:=\sup_{y,z \in \Td, y \neq z} \frac{|v(y)-v(z)|}{|y-z|}.
\end{equation}
 By $C^{0,1}(\Td)$ we denote the space of functions $v:\, \Td \to \R^{m+1}$ with $\|v\|_{\Lip} < \infty$. From Lemma~\ref{lemPi} it follows that for $v\in C^{0,1}(\Td)$ with $\min_{x \in \Td}|v(x)| >0$ we have
\begin{equation} \label{Lipbound1}
  \|\Pi v\|_{\Lip} \leq \frac{\|v\|_{\Lip}}{\min_{x \in \Td}|v(x)|}.
\end{equation}

\subsection{Stability analysis of the semi-discrete thresholding scheme} \label{subsectstab1}
For well-posedness and stability of the iteration  \eqref{thresholding} we have to control $|(p_h\ast u)(x)|$ pointwise for $x \in \Td$ and given $u$ with $|u|=1$ on $\Td$. 
In the following lemma we use the Lipschitz seminorm $\|u\|_{\Lip}$ and a second moment of $q_{2h}$ to obtain control of $1-|(q_h\ast u)(x)|^2$. The conditions on $q_h$ that we need are satisfied by the heat kernel $p_h$, but also for an approximation of $p_h$ that will be introduced in Section~\ref{secfullydiscrete} below. 
\begin{lemma} \label{lemma1}
 Let $(q_h)_{h>0}$ be a collection of $2 \pi$-periodic functions $q_h: \Td \to \R$ that satisfy:
 \begin{equation} \label{cond}
   q_h \geq 0 \quad \text{on}~~\Td,~q_h(x)=q_h(-x)\quad \text{on}~~\Td,\int_\Td q_h(x)\, dx=1, ~  q_{h_1}\ast q_{h_2} = q_{h_1+h_2}.
 \end{equation}
For $u: \Td \to \Ss$ the following holds for all $x \in \Td$:
\begin{equation} \label{reslem1}
 0 \leq 1- |(q_h\ast u)(x)|^2 \leq \tfrac12 \int_\Td \min\{4, \|u\|_{\Lip}^2|y|^2 \} q_{2h}(y) \, dy .
\end{equation}
\end{lemma}
\begin{proof}
 Take $x \in \Td$ and note  
 \begin{align*}
0 \leq  & \tfrac12 \int_\Td \int_\Td |u(y)-u(z)|^2q_h(x-y) q_h(x-z)\, dy \, dz \\
  =& \tfrac12 \int_\Td \int_\Td \big( |u(y)|^2-2 u(y)\cdot u(z)+ |u(z)|^2\big)q_h(x-y) q_h(x-z)\, dy \, dz \\
  =& \int_\Td \int_\Td \big(1- u(y)\cdot u(z)\big)q_h(x-y) q_h(x-z)\, dy \, dz \\
  =& 1- \left( \int_\Td u(y)q_h(x-y)\, dy \right) \cdot \left(\int_\Td u(z)q_h(x-z)\, dz \right)= 1-|(q_h\ast u)(x)|^2.  
 \end{align*}
Furthermore, using $q_h \geq 0$, $|u|=1$, the change of variable $y=\eta-\xi$ and  $q_h(x)=q_h(-x)$ we obtain
\begin{align*}
 & \int_\Td \int_\Td |u(y)-u(z)|^2q_h(x-y) q_h(x-z)\, dy \, dz  \\
  = & \int_\Td \int_\Td |u(x-\xi)-u(x-\eta)|^2 q_h(\xi) q_h(\eta)\, d\xi \, d\eta \\
  \leq &   \int_\Td   \int_\Td \min \{4, \|u\|_{\Lip}^2 |\xi - \eta|^2 \}q_h(\xi) q_h(\eta)\, d\xi \, d\eta \\
  = &   \int_\Td   \int_\Td \min \{4, \|u\|_{\Lip}^2 |y|^2 \}q_h(\xi) q_h(y+\xi)\, d\xi \, dy \\
   = &   \int_\Td  \min \{4, \|u\|_{\Lip}^2 |y|^2 \} (q_h\ast q_h)(y) \, dy=\int_\Td  \min\{4,\|u\|_{\Lip}^2 |y|^2 \} q_{2h}(y) \, dy.
\end{align*}
Combining these results completes the proof. 
\end{proof}
\ \\[1ex]
Based on this lemma we derive an estimate for the kernel $p_t$ in \eqref{heatsolution}.  Below $c$ denotes a constant that may have different values at different instances. 
\begin{lemma} \label{lemest1dkernel}
 For a suitable constant $c_s$ independent of $h\in(0,\tfrac12 )$  (but dependent on $d$) the following holds for $p_t$ defined in \eqref{heatsolution}:
 \begin{equation} \label{estimateK1}
  0 \leq 1- |(p_h\ast u)(x)|^2 \leq c_s \|u\|_\Lip \min\{\|u\|_\Lip,1\} h \quad\text{for all}~x \in \Td, ~ u \in \Lip(\Td \to \Ss).
 \end{equation}
\end{lemma}
\begin{proof}
We  apply Lemma~\ref{lemma1} with $q_h=p_h$. Note that all assumptions are satisfied. For $u:\, \Td=[-\pi,\pi)^d \to \Ss,~ u \in \Lip(\Td)$, this yields
\begin{equation} \label{h4}
0 \leq 1- |(p_h\ast u)(x)|^2 \leq  \int_{\Td} \min\{4, \|u\|_\Lip^2 |y|^2 \} p_{2h}(y) \, dy.
\end{equation}
We take $0<t<1$ and claim:
\begin{equation} \label{h1}
 p_t(x) \leq \frac{c}{|x|^{d+1}}   t \quad \text{for all} ~x \in \Td \setminus\{0\}. 
\end{equation}
For $d=1$ this immediately follows from \eqref{1dkernel} and $\frac{(1+e^{-t})(1-e^{-t})}{(1-e^{-t})^2+ 4 e^{-t}\sin^2(\tfrac12 x)} \leq c \frac{1-e^{-t}}{x^2} \leq \frac{c}{x^2}   t$.
For the general case we use the representation in \eqref{heatsolution} and note that for the $k=0$ term we have
\begin{equation} \label{term0}
  \frac{t}{(|x|^2 +t^2)^{\frac{d+1}{2}}} \leq \frac{t}{|x|^{d+1}}.
\end{equation}
For $x \in \Td$ and $k \in \Z^d \setminus \{0\}$, componentwise for each $i$ with $k_i \neq 0$:
\[
  |x_i + 2k_i\pi| \geq 2|k_i|\pi - |x_i| \geq 2|k_i|\pi - \pi = \pi(2|k_i|-1) \geq \pi|k_i|.
\]
Squaring and summing over $i$ with $k_i \neq 0$ gives $|x+2k\pi|^2 \geq \pi^2|k|^2$. Hence
\[
  \sum_{k\neq 0} \frac{t}{(|x+2k\pi|^2+t^2)^{(d+1)/2}}
   \leq  t \sum_{k\neq 0} \frac{1}{\pi^{d+1}|k|^{d+1}} = C_d\, t,
\]
and combining this with \eqref{term0} proves the claim \eqref{h1}. 
If $\|u\|_{\Lip}=0$ then $u$ must be constant and \eqref{estimateK1} holds. Consider $\|u\|_{\Lip}  >0$.   For $y \in \Td$ we have $|y| \leq \sqrt{d}\, \pi =: c_0$. First consider the case  $\|u\|_{\Lip}\leq \frac{2}{c_0}$, which implies $\|u\|_{\Lip}^2|y|^2 \leq 4$ for $y \in\Td$.   We obtain using  $2h <1$ and \eqref{h1}: 
\begin{equation} \label{K1} \begin{split}
 \int_{\Td} \min\{4, \|u\|_\Lip^2|y|^2 \} p_{2h}(y) \, dy & \leq  \|u\|_{\Lip}^2\int_{\Td} |y|^2 p_{2h}(y) \, dy 
 \\ & \leq c \|u\|_{\Lip}^2 h \int_{\Td} \frac{1}{|y|^{d-1}}\, dy  \leq c  \|u\|_{\Lip}^2 h.
\end{split} \end{equation}
Now consider $\|u\|_{\Lip} > \frac{2}{c_0}$. We introduce, for $r >0$, the balls $B(r):=\{\, x \in \R^d\,|\, |x| < r\,\}$, $B_\infty(r):=\{\, x \in \R^d\,|\, \|x\|_\infty < r\,\}$. Note that $\Td=B_\infty(\pi)$ and $B(r) \subset B_\infty(r) \subset B(\sqrt{d}\,r)$. We obtain, with $c_u:=\frac{2}{\sqrt{d} \,\|u\|_\Lip} < \pi$ and  using \eqref{h1},
\[
\begin{split}
& \int_{\Td} \min\{4, \|u\|_\Lip^2|y|^2 \} p_{2h}(y) \, dy \leq \|u\|_{\Lip}^2\int_{B_\infty(c_u)} |y|^2 p_{2h}(y)\, dy + 4\int_{B_\infty(\pi)\setminus B_\infty(c_u)} p_{2h}(y)\, dy   \\
 & \leq  c  \|u\|_{\Lip}^2 h  \int_{B(\sqrt{d}\, c_u)} \frac{1}{|y|^{d-1}} \, dy +  c h \int_{B(\sqrt{d}\, \pi)\setminus B(c_u)} \frac{1}{|y|^{d+1}}\, dy\\
 & \leq  c  \|u\|_{\Lip}^2 h \int_0^{\sqrt{d}\, c_u} 1\, dr + c h \int_{c_u}^{\sqrt{d}\, \pi} \frac{1}{r^2}\, dr
 \leq c \|u\|_{\Lip}^2 c_u h + \frac{c}{c_u} h = c \|u\|_{\Lip} h.                              
                            \end{split}
\]
Combining this with the estimate  \eqref{K1}  yields the bound in \eqref{estimateK1}.
\end{proof}
\begin{remark} \label{rem1} \rm
We discuss the estimate \eqref{estimateK1}. This result yields control of the deviation of $|(p_h\ast u)(x)|$ from the norm 1 constraint in terms of the step size $h$ and the smoothness measure $\|u\|_\Lip$.  For $\|u\|_\Lip \leq 1$ we have a quadratic term $\|u\|_\Lip^2$ and for $\|u\|_\Lip \geq 1$  a linear dependence on $\|u\|_\Lip $.  Consider, for $d=1$ and $m=1$  the example $u(x):=( \cos (kx),\sin (kx))$, $k \in \mathbb{N}$, hence $|u|=1$. For this function we have  $(p_h\ast u)(x)= e^{-k h} (\cos(kx),\sin (kx))$ and thus $|(p_h\ast u)(x)|^2=e^{-2kh}$. Furthermore $\|u\|_\Lip\sim k$ and we obtain
\[
  1- |(p_h\ast u)(x)|^2= \frac{1-e^{-2kh}}{kh} \,  k h =: c_{h,k} \, k h \sim c_{h,k}\|u\|_\Lip h,  
\]
with $ c_{h,k}=\frac{1-e^{-2kh}}{kh} \to 2$ for $h \downarrow 0$. This example shows that the result \eqref{estimateK1} is sharp. 
\end{remark}

For controlling the error accumulation in the thresholding iteration we use the following lemma.
\begin{lemma} \label{lemcontrol}
 Let $M \in \Bbb{N}$, $T_e >0$ and $h$ be related by $M h=T_e$. For $\alpha_0 >0$ consider the recursion
 \begin{equation} \label{recursion}
   \alpha_{n+1}=(1 +h \,\alpha_n \min\{\alpha_n,1\})\alpha_n, \quad n=0,\ldots, M-1.
 \end{equation}
 Consider the ordinary differential equation $y'(x)=y(x)^2 \min \{y(x),1\}$, $x \geq 0$, $y(0)=\alpha_0$, with solution denoted by $y_{\alpha_0}$. 
The following holds:
\begin{align}
\text{If $\alpha_0 \geq 1$ and $\alpha_0 T_e <1$ then}&~\alpha_n \leq y_{\alpha_0}( T_e) < \infty \quad \text{for all}~0 \leq n \leq M, \label{control1}
\\
\text{If $\alpha_0 <1$ and $\alpha_0^2 T_e < \tfrac12(1+\alpha_0^2)$ then}&~\alpha_n \leq y_{\alpha_0}( T_e) < \infty \quad \text{for all}~0 \leq n \leq M. \label{control2}
\end{align}
\end{lemma}
\begin{proof}
For the case $\alpha_0 \geq 1$ the solution of the differential equation $y'(x)=y(x)^2 \min \{y(x),1\}$ is given by $y_{\alpha_0}(x)=\frac{\alpha_0}{1- \alpha_0 x}$, $x \in [0,\alpha_0^{-1})$. Thus we have
\begin{equation} \label{R1}
   y_{\alpha_0}(x) \leq y_{\alpha_0}(x_e) \quad \text{for all}~x \in [0,x_e]\quad \text{and}~\alpha_0 x_e <1.
\end{equation}
Now consider $\alpha_0 \in (0,1)$. Define $\hat x:=\tfrac12(\alpha_0^{-2}-1)$. The solution is given by
\begin{align*}
   y_{\alpha_0}(x)&= \frac{\alpha_0}{\sqrt{1-2 \alpha_0^2 x}} \quad x \in [0,\hat x], \\
   y_{\alpha_0}(x) &= \frac{\alpha_0^2}{\tfrac12(1+\alpha_0^2)- \alpha_0^2 x} \quad x \in \big[\hat x,\tfrac12 (\alpha_0^{-2}+1)\big). 
\end{align*}

Note that $y_{\alpha_0}(\hat x)=1$. Thus we have
\begin{equation} \label{R2}
 y_{\alpha_0}(x) \leq y_{\alpha_0}(x_e)  \quad\text{for all}~x \in [0,x_e]\quad \text{and}~\alpha_0^2 x_e < \tfrac12(1+\alpha_0^2).
\end{equation}
Take $x_e$ as in \eqref{R1} ($\alpha_0 \geq 1$) or in \eqref{R2} ($\alpha_0 <1$) and consider the Euler discretization of the differential equation on $[0,x_e]$ with step size $h=x_e/M$, $M \in \Bbb{N}$, i.e., $y_0=\alpha_0$, $y_{n+1}= y_n +h f(y_n)$, $n=0,\ldots, M-1$, with $f(z):=z^2 \min\{z,1\}$.  Note that for the solution $y_{\alpha_0}$ we have $y_{\alpha_0} \geq 0$, $y_{\alpha_0}' \geq 0$, and $f'(z)\geq 0$ for $z \geq 0$. From this we obtain with $t_n:=nh$,  $y_{\alpha_0}(t_{n+1})= y_{\alpha_0}(t_n) + \int_{t_n}^{t_{n+1}} f(y_{\alpha_0}(s))\, ds \geq y(t_n) + h f(y_{\alpha_0}(t_n))$. Combining this with the Euler recursion it 
follows that $y_{\alpha_0}(t_n)- y_n \geq 0 $ for all $n=0,\ldots, M$, holds. 
The Euler method is the recursion given in \eqref{recursion} with $T_e=x_e$. Using $\alpha_n=y_n\leq y_{\alpha_0}(t_n)$ and the results in \eqref{R1} and \eqref{R2} completes the proof. 
\end{proof}
\medskip
\begin{remark} \label{remneces}
\rm As shown in the proof above, the solution of the differential equation $y'(x)=y(x)^2 \min \{y(x),1\}$, $x \geq 0$, $y(0)=\alpha_0$, is defined on a bounded domain $[0,x_{\rm crit})$ with $\lim_{x \uparrow x_{\rm crit}}y(x)=\infty$. From this it follows that the smallness  conditions for  $\alpha_0 T_e$ and $\alpha_0^2 T_e$, cf. \eqref{R1} and \eqref{R2}, cannot be avoided for uniform (in $h$) boundedness estimates for $(\alpha_n)_{0 \leq n \leq M}$.   Clearly the solution of the recursion \eqref{recursion} is bounded by the solution of the simpler recursion $\tilde  \alpha_{n+1}=(1 +h \,\tilde \alpha_n )\tilde \alpha_n$, $n\geq 0$, $\tilde \alpha_0= \alpha_0$. For the latter one obtains (with the same arguments as in the proof above) for $\alpha_0 >0$  the bound $\tilde \alpha_n \leq \frac{\alpha_0}{1-\alpha_0 T_e}$ for all $0 \leq n \leq M$, provided the smallness condition $\alpha_0 T_e <1$ is satisfied. Due to the $\min$ operation in \eqref{recursion} we obtain in \eqref{control2} a (much) less restrictive smallness condition for small initial values  $\alpha_0$ ($\alpha_0 < 1$). 
\end{remark}
\medskip

Using the notation $\alpha_0^-:=\min\{\alpha_0,1\}$ the results \eqref{control1}-\eqref{control2} can be compactly summarized:
\begin{equation} \label{compact}
 \text{If}~\alpha_0 \alpha_0^- T_e < \tfrac12\big(1+(\alpha_0^{-})^2 \big)\quad \text{then}~\alpha_n \leq y_{\alpha_0}(T_e) < \infty \quad \text{for all}~0 \leq n \leq M.
\end{equation}

Based on the results derived above we obtain the following stability result for the thresholding method \eqref{thresholding}. Recall that in \eqref{thresholding} we use a step size $h$ with $Mh=T$ and $T$ the endpoint of the time domain in the half-harmonic heat flow problem \eqref{eq:harmonic}. 
\begin{theorem} \label{thmstability}
Let $u^0=u_0 \in C^{0,1}(\Td)$ be the initial value of the method \eqref{thresholding}. Assume that the smallness condition \eqref{compact} is satisfied with $\alpha_0:= \|u^0\|_\Lip$ and $T_e:=c_sT $, with  $c_s$ as in \eqref{estimateK1} and denote the corresponding upper bound in \eqref{compact} by $y_{\alpha_0}(T_e)=:C_{\rm stab}=C_{\rm stab}(\|u^0\|_\Lip,T,c_s)$. Then for all $h\in (0,\tfrac12)$ with $h c_s C_{\rm stab} <\tfrac12 $  the method \eqref{thresholding}  is well-defined and the following holds:
\begin{equation}\label{Stabmain}
   \|u^n\|_\Lip \leq C_{\rm stab}  \quad 0 \leq n \leq M.
\end{equation}
\end{theorem}
\begin{proof}
We show the following: let for given $n$, $0 \leq n \leq M-1$, $u^n$ satisfy $\|u^n\|_\Lip \leq C_{\rm stab}$, then $u^{n+1}$ is well-defined and satisfies $\|u^{n+1}\|_\Lip \leq C_{\rm stab}$. Note that for $n=0$ we have $\|u^0\|_\Lip=\alpha_0 \leq y_{\alpha_0}(T_e)=C_{\rm stab}$, due to $y_{\alpha_0}(0)=\alpha_0$ and $y_{\alpha_0}'(x) \geq 0$. Assume $u^n$ satisfies $\alpha_n:=\|u^n\|_\Lip \leq C_{\rm stab}$. Per construction we have $|u^n|=1$. From Lemma~\ref{lemest1dkernel} we obtain  
\[
  \min_{x \in \Td} |(p_h\ast u^n)(x)|^2 \geq 1-   c_s h\, \alpha_n \min\{\alpha_n,1\}. 
\]
Using the assumption $h c_s C_{\rm stab} <\tfrac12$ we obtain that $\min_{x \in \Td} |(p_h\ast u^n)(x)| >0$, i.e., $u^{n+1}$ is well-defined and
\begin{equation} \label{l1}
   \frac{1}{\min_{x \in \Td} |(p_h\ast u^n)(x)|} \leq \frac{1}{(1-   c_s h\, \alpha_n \min\{\alpha_n,1\})^\frac12} \leq 1+c_s h \, \alpha_n \min\{\alpha_n,1\}.
\end{equation}
Using $\|p_h\|_{L^1(\Td)} =1$ it follows that $\|p_h \ast u^n\|_{\Lip} \leq  \| u^n\|_{\Lip} $. Combining this with  \eqref{l1} and the Lipschitz bound for the  normalization $\Pi$, cf. Lemma~\ref{lemPi} or \eqref{Lipbound1}, yields
\begin{equation} \label{stabestimate} \begin{split} 
 \alpha_{n+1} & =\|u^{n+1}\|_\Lip = \|\Pi(p_h \ast u^n)\|_\Lip \leq \frac{\|p_h \ast u^n\|_\Lip}{\min_{x \in \Td} |(p_h\ast u^n)(x)|}  \\ & \leq (1+c_s h \, \alpha_n \min\{\alpha_n,1\})\alpha_n. 
\end{split} \end{equation}
This is the recursion studied in Lemma~\ref{lemcontrol}. In that lemma we use step size $h=T_e/M$. To have the correct correspondence we set $c_s h= c_s T/M=T_e/M$, hence $T_e=c_s T$. The result of the lemma, cf.~\eqref{compact}, yields $\alpha_{n+1} \leq C_{\rm stab}$, which completes the proof. 
\end{proof}
\ \\[1ex]
For this half-harmonic map heat flow problem blow-up in finite time may occur. This means that there is a (singular) point $T_0<\infty$  for which there is energy concentration in the sense $\limsup_{t\uparrow T_0}\sup_x \int_{B_R(x)}|(-\Delta)^{1/4}u(t)|^2\,dy \ge \varepsilon > 0$ for all $R>0$, cf.~\cite[Theorem~1.7]{Wettstein2023}. Due to $\| (-\Delta )^{1/4} u\|_{L^\infty} \lesssim \|u\|_{C^{0,1}} $ this implies $\limsup_{t\uparrow T_0}\|u(t)\|_{C^{0,1}} = \infty$. In view of this, it is natural that some smallness condition is needed to obtain a uniform stability estimate as in \eqref{Stabmain}.

\subsection{Convergence analysis of the semi-discrete thresholding scheme} \label{secconvergence}
We derive a first order error bound (in $h$) for the thresholding scheme \eqref{thresholding}.
\begin{theorem} \label{Thmconvergence}
 We assume that the half-harmonic map heat flow problem \eqref{eq:harmonic} has a sufficiently smooth solution $u$, and write $u(t_n):=u(nh,\cdot)$. Let the assumptions of Theorem~\ref{thmstability} be satisfied. For the iterates $u^n$ of the scheme \eqref{thresholding} the error estimate
 \begin{equation} \label{errestimateI}
  \|u^n - u(t_n)\|_{L^2} \leq C \, h, \quad 0\leq n \leq M,
 \end{equation}
holds for $h$ sufficiently small and with a constant $C$ that is independent of $h$, but depends on the stability constant $C_{\rm stab}$ and on derivatives of $u$.  
\end{theorem}
\begin{proof}
Using Lemma~\ref{lemmApprox} and a first order difference approximation of the time derivative we obtain
\begin{align*}
  u(t_{n+1})-u(t_n) & =- h \, D\Pi(u(t_n))\big((-\Delta)^{\frac12} u(t_n)\big) + \mathcal{O}(h^2)  \\ & = \Pi\big(p_h \ast u(t_n)\big) - u(t_n) + h E_{u(t_n)}(h)+ \mathcal{O}(h^2), 
\end{align*}
with $E_{u(t_n)}(h)$ as in Lemma~\ref{lemmApprox}. The solution $u$ is sufficiently smooth such that $ \sup_{t \in [0,T]} |E_{u(t)}| \leq c h $ (this could be made precise by tracking the smoothness needed in the proof of Lemma~\ref{lemmApprox}.) Thus we have
\begin{equation} \label{Err1}
   u(t_{n+1}) = \Pi\big(p_h \ast u(t_n) \big) + \mathcal{O}(h^2).
\end{equation}
Theorem~\ref{thmstability} implies that the iterates $u^n$, $0 \leq n \leq M$, are well-defined. Set  $e_n := \|u^n - u(t_n)\|_{L^2}$. Subtracting \eqref{thresholding} from \eqref{Err1}  yields
  \[
    e_{n+1}=  \|u^{n+1} - u(t_{n+1})\|_{L^2}\leq \|\Pi(p_h \ast u^n) - \Pi(p_h \ast u(t_n))\|_{L^2} +  \mathcal{O}(h^2).
  \]
  Define $C_u:=\max_{t \in [0,T]}\|u(t)\|_\Lip$. From Lemma~\ref{lemest1dkernel} it follows that $\min_{x \in \Td}|(p_h \ast u(t))(x)|^2 \geq 1- c_s C_u h$. Hence, for $h$ sufficiently small we have $\max_{x \in \Td}|(p_h \ast u(t))(x)|^{-1} \leq 1+ c_s C_u h$. Theorem~\ref{thmstability} yields $\max_{x \in \Td}|(p_h \ast u^n)(x)|^{-1} \leq 1+c_s C_{\rm stab}  h$, cf. \eqref{l1}.   With Lemma~\ref{lemPi} and  $\|p_t \ast v\|_{L^2} \leq \|v\|_{L^2}$ we thus obtain
  \[
    \|\Pi(p_h \ast u^n) - \Pi(p_h \ast u(t_n))\|_{L^2} \leq (1+Ch)\|p_h \ast (u^n -u(t_n))\|_{L^2}
    \leq (1+Ch)\,e_n.
  \]
Hence, 
 \[ e_{n+1} \leq (1+ch)\,e_n + c h^2,
 \]
and  a standard recursive argument, using $e_0=0$,  completes the proof.
\end{proof}
\ \\
\begin{remark} \label{Remnorms} \rm 
We discuss the role of the different norms used in the analysis above. The semi-discrete thresholding scheme is given by $u^{n+1}(x)=\Pi\big((p_h\ast u^n)(x)\big)= \frac{ (p_h\ast u^n)(x)}{|(p_h\ast u^n)(x)|}$. A key point in our analysis control  of  $\|1-|p_h \ast u^n(\cdot)|\|_{L^\infty}$. For this we use the Lipschitz norm $\|u^n\|_\Lip$, cf. Lemma~\ref{lemma1}. For stability we then use estimates  $\|p_h\ast u^n\|_\Lip \leq \|u^n\|_\Lip$ and, based on \eqref{Lipbound1},  $\|\Pi (p_h\ast u^n)\|_\Lip \leq (1+ch)\|p_h\ast u^n\|_\Lip $.  For the analysis of the local truncation error, cf. Lemma~\ref{lemmApprox}, the Lipschitz norm is not suitable. Instead we take the $L^2$-norm. To control the error propagation in the proof of convergence above we use  $\|p_h\ast v\|_{L^2} \leq \|v\|_{L^2}$ and $\|\Pi (v)- \Pi(w)\|_{L^2} \leq \|v-w\|_{L^2}/\min_{x \in \Td}(|v(x)|,|w(x)|) $, cf. Lemma~\ref{lemPi}.
\end{remark} 
\section{Fully discrete thresholding scheme} \label{secfullydiscrete}
We now consider discretization in space by approximation in the finite dimensional  space 
\begin{equation} \label{Fourierspace} U_N:={\rm span} \{ e^{i k\cdot x}\,|\, \|k\|_\infty \leq N\}
\end{equation}
 spanned by all Fourier modes with  frequency at most $N$ (in each coordinate direction). 
The $L^2$-orthogonal projection $L^2(\Td) \to U_N$ is denoted by $P_N$. We consider the fully discrete thresholding scheme, with $u^0_N=u_0$:
\begin{equation} \label{thresholdingdiscrete}
  u^{n+1}_N(x)= \Pi\big((p_h\ast P_N u^n_N)(x)\big)=\frac{ (p_h\ast P_N u^n_N)(x)}{|(p_h\ast P_N u^n_N)(x)|}, \quad x \in \Td, ~ 0 \leq n\leq M-1.
\end{equation}
Below we derive stability and convergence results for this scheme. In the analysis we follow a similar approach as for the semi-discrete scheme.  The key elementary property that we use is that we can shift the Fourier projection $P_N$ to the kernel:
\begin{equation} \label{thresholdingdiscreteA} \begin{split}
 u^{n+1}_N(x) & = \frac{ (p_h\ast P_N u^n_N)(x)}{|(p_h\ast P_N u^n_N)(x)|}= \frac{ (p_{h,N}\ast u^n_N)(x)}{|(p_{h,N}\ast  u^n_N)(x)|}, ~x \in \Td, \\  p_{h,N}(x) & := (2 \pi)^{-d}\sum_{\|k\|_\infty \leq N} e^{-h|k|} e^{i k\cdot x}. 
\end{split} \end{equation}

\subsection{Stability analysis of the fully discrete thresholding scheme} \label{subsectstab2}
We derive stability estimates for the scheme \eqref{thresholdingdiscrete}. A very similar result is derived in \cite{KMS26}[Lemma 2.1]. 
\begin{lemma} \label{lemstabgeneral} Assume $N \in \mathbb{N}$ and $h \in (0,T]$ satisfy
\begin{equation} \label{conditionN}
  N \geq (d+1)\sqrt{d}\, \frac{\left|\ln\big( c_{d,T} h\big)\right|}{h},  
\end{equation}
with a suitable constant $c_{d,T}$ (depending on $d$ and $T$) that is independent of $N$ and $h$. Then $p_{h,N}(x) \geq 0$ holds for all $x \in \T^d$.
\end{lemma}
\begin{proof}
From \eqref{heatsolution} we obtain, using $|x|^2+h^2 \leq d \pi^2 +T^2$:
\[
  p_{h}(x)= c_d h \sum_{k \in \Bbb{Z}^d} \big(|x+2k \pi|^2+h^2\big)^{-\frac{d+1}{2}} \geq c_d h  \big(|x|^2+h^2\big)^{-\frac{d+1}{2}} \geq c_d   \big(d \pi^2+T^2\big)^{-\frac{d+1}{2}}h =:c^\ast h, 
\]
with $c^\ast>0$ that depends on $d$ and $T$. In the remainder of the proof we use constants, denoted by $c$, that may depend on $d$ and $T$, but are independent of $h$ and $N$. A sufficient condition for  $\min_{x \in \Td} p_{h,N}(x) \geq 0$ to hold is
\begin{equation} \label{suffcond}
 \|p_{h,N}-p_h\|_{L^\infty} \leq c^\ast h.
\end{equation}
Note that
\[
 \|p_{h,N}-p_h\|_{L^\infty} \leq \sum_{\|k\|_\infty > N} e^{-h|k|} \leq \sum_{\|k\|_\infty > N} e^{- \frac{h}{\sqrt{d}} \|k\|_1} = \sum_{k \in \Bbb{Z}^d} e^{- \frac{h}{\sqrt{d}}\|k\|_1}-\sum_{\|k\|_\infty \leq N} e^{- \frac{h}{\sqrt{d}} \|k\|_1}.
\]
Introduce the notation $\tilde h:=\frac{h}{\sqrt{d}}$,  $S:=\sum_{k \in \Bbb{Z}} e^{-\tilde h |k|}$, $S_N:=\sum_{k \in \Bbb{Z},|k| \leq N} e^{-\tilde h |k|}$, and note that $\sum_{\|k\|_\infty \leq N} e^{-\tilde h \|k\|_1} = \prod_{i=1}^d \sum_{|k_i| \leq N} e^{-\tilde h |k_i|}$ holds. Hence,
\[
  \|p_{h,N}-p_h\|_{L^\infty} \leq S^d - S_N^d,
\]
and a sufficient condition for \eqref{suffcond} to hold is
\[
   S^d-S_N^d \leq c^\ast h. 
\]
Note the estimates
\begin{align*}
  & 0\leq S_N\leq S \leq -1+2 \sum_{k=0}^\infty e^{-\tilde h k}= \frac{1+e^{-\tilde h}}{1-e^{-\tilde h}} \leq c \tilde h^{-1} \leq c h^{-1}, \\
  & S-S_N = 2 \sum_{k=N+1}^\infty e^{-\tilde h k} = \frac{e^{-\tilde h(N+1)}}{1-e^{-\tilde h}}\leq \frac{c}{h} e^{-
  \frac{h}{\sqrt{d}}N}.
\end{align*}
Using $a^d-b^d \leq d a^{d-1}(a-b)$ for $0 \leq b \leq a$ we obtain $S^d-S_N^d \leq d S^{d-1}(S-S_N) \leq c h^{-d} e^{- \frac{h}{\sqrt{d}} N}$, and thus the following sufficient condition for \eqref{suffcond} to hold:
\[
  c h^{-d} e^{- \frac{h}{\sqrt{d}} N} \leq c^\ast h \quad \Leftrightarrow\quad - \frac{h}{\sqrt{d}} N\leq \ln \left( \frac{c^\ast}{c} h^{d+1}\right) \quad \Leftrightarrow\quad N \geq (d+1)\sqrt{d}\, \frac{\left| \ln (c_{d,T} h)\right|}{h}, 
\]
with $c_{d,T}=\big( \frac{c^\ast}{c} \big)^{\frac{1}{d+1}}$. This completes the proof. 
\end{proof}
\ \\[1ex]
The crucial condition \eqref{conditionN} is discussed in Section~\ref{secCondition} below. 
The rest of the stability analysis goes along the same lines as in the semi-discrete case.
\begin{lemma} \label{lemlowerdiscrete} Let \eqref{conditionN} be satisfied.
 For a suitable constant $c_s$, independent of $h$ and $N$, the following holds:
 \begin{equation} \label{estimateK1discr}
  0 \leq 1- |(p_{h,N}\ast u)(x)|^2 \leq c_s \|u\|_\Lip \min\{\|u\|_\Lip,1\} h \quad\text{for all}~x \in \Td, ~ u \in \Lip(\Td \to \Ss).
 \end{equation}
\end{lemma}
\begin{proof}
 We  apply Lemma~\ref{lemma1} with $q_h=p_{h,N}$. Note that all assumptions are satisfied. For $u:\, \Td \to \Ss,~ u \in \Lip(\Td)$ this yields
\begin{equation} \label{h8}
0 \leq 1- |(p_{h,N}\ast u)(x)|^2 \leq  \tfrac12 \int_{\Td} \min\{4, \|u\|_\Lip^2 |y|^2 \} p_{2h,N}(y) \, dy, \quad x \in \Td.
\end{equation}
We need an analogue of the estimate \eqref{h1} for $t=2h$ and $p_t$ replaced by $p_{2h,N}$. Note that due to \eqref{conditionN} we have $\|p_{h,N}-p_h\|_{L^\infty} \leq ch$, cf. \eqref{suffcond}. Using this and \eqref{h1} yields 
\begin{equation} \label{h1discrete}
 p_{h,N}(x) \leq p_{h}(x)+ \|p_{h,N}-p_h\|_{L^\infty} \leq \frac{c}{|x|^{d+1}}   h + c h \leq \frac{c}{|x|^{d+1}}   h \quad \text{for all} ~x \in \Td \setminus\{0\}. 
\end{equation}
Using this, all arguments used in the proof of Lemma~\ref{lemest1dkernel} for derivation of a bound for the right handside in \eqref{h8} apply and yield the result \eqref{estimateK1discr}. 
\end{proof}
\ \\[1ex]
Based on the results derived above we obtain the following stability result for the fully discrete thresholding method \eqref{thresholdingdiscrete}. Note that this stability result is of exactly the same form as for the semi-discrete scheme in Theorem~\ref{thmstability}. 
\begin{theorem} \label{thmstabilitydiscrete}
Let $u^0_N=u_0 \in C^{0,1}(\Td)$ be the initial value of the method \eqref{thresholdingdiscrete}. Assume that the smallness condition \eqref{compact} is satisfied with $\alpha_0:= \|u_0\|_\Lip$ and $T_e:=c_sT $, with  $c_s$ as in \eqref{estimateK1discr} and denote the corresponding upper bound in \eqref{compact} by $y_{\alpha_0}(T_e)=:C_{\rm stab}=C_{\rm stab}(\|u_0\|_\Lip,T,c_s)$. Take  $h\in (0,\tfrac12)$ with $h c_s C_{\rm stab} <\tfrac12 $ and  assume \eqref{conditionN} holds. Then the method \eqref{thresholdingdiscrete}  is well-defined and the following holds:
\begin{equation}\label{Stabmaindiscrete}
   \|u^n_N\|_\Lip \leq C_{\rm stab}  \quad 0 \leq n \leq M.
\end{equation}
\end{theorem}
\begin{proof}
The proof of Theorem~\ref{thmstability}  applies with $p_h$ replaced by $p_{h,N}$. Note that for the latter we have the pointwise estimate  \eqref{estimateK1discr} which replaces \eqref{l1}. Furthermore,  due to the positivity property we have $\|p_{h,N}\|_{L^1} =1$  and thus the crucial stability estimate
\begin{equation} \label{Stab8}
 \|p_{h,N} \ast u_N^n\|_{\Lip} \leq  \| u_N^n\|_{\Lip} 
 \end{equation}
 holds for the discrete kernel $p_{h,N}$, too (cf. Remark~\ref{Remnorms}). 
\end{proof}
\subsection{The condition \eqref{conditionN}} \label{secCondition}  
\begin{figure}[ht!]
	\centering\includegraphics[width=0.6\textwidth]{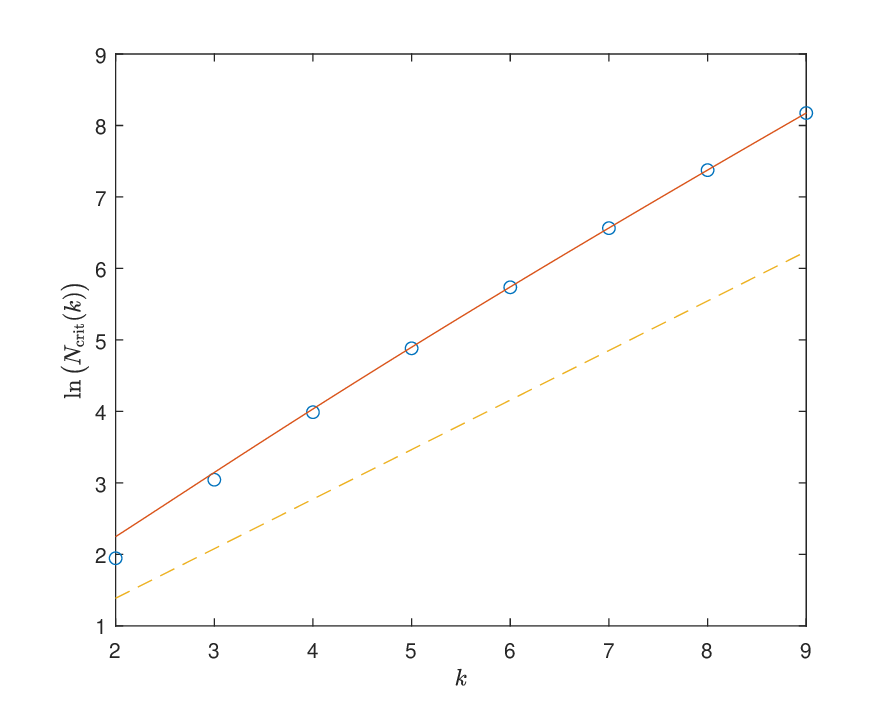}
	\caption{Functions $k \to \ln \big(N_{\rm crit}(k)\big)$ ('o'), for discrete $k$ values, $k \to \ln \big(U(k)\big)$ (continuous curve) for $k \in [2,9]$, $k \to \ln\big(\tilde U(k))=k \, \ln 2$ ('$- -$') for $k \in [2,9]$. \label{FigNcritical}}
\end{figure}

The condition \eqref{conditionN} is not favorable in our setting, where we combine a first order Euler time discretization with a high order spectral spatial discretization. In this section we study  necessity of the condition \eqref{conditionN} for positivity of the discrete kernel  and explain why in our analysis this condition  cannot be avoided. We consider the case $d=1$, for which  we can make use of the explicit representation of the projected kernel
\begin{equation} \label{projkernel}
  2 \pi \, p_{h,N}(x)=1+2 \sum_{k=1}^N e^{-h k} \cos (k x).
\end{equation}
In the proof of the positivity of $p_{h,N}$ in Lemma~\ref{lemstabgeneral}  we used the sufficient condition \eqref{suffcond} with $c^\ast h$ such that $\min_{x \in \Td} p_{h}(x) \geq c^\ast h$.  Using the representation \eqref{1dkernel} and elementary computations we obtain
\[
  2 \pi \, p_{h}(x) \geq \frac{1-e^{-h}}{1+e^{-h}} \geq \tfrac12 h \, \frac{1-e^{-h}}{h} \geq\tfrac12 h \frac{1-e^{-h_0}}{h_0} \quad \text{for all}~ h \in(0, h_0]. 
\]
For simplicity we restrict to $0< h \leq \tfrac12=:h_0$, i.e., $p_h(x) \geq (2 \pi)^{-1}\tfrac38 h= \frac{3}{16 \pi} h=:c^\ast h$ then holds. Furthermore, using $1-e^{-y} \geq \tfrac34 y$ for $0 \leq y \leq \tfrac12$, we obtain
\[
  \|p_{h,N}-p_h\|_{L^\infty} \leq \frac{1}{\pi} \sum_{k=N+1}^\infty e^{-hk} = \frac{1}{\pi} \frac{e^{-h(N+1)}}{1-e^{-h}} \leq \tfrac{4}{3 \pi} h^{-1} e^{-hN}, \quad h \in (0,h_0].
\]
Hence, the sufficient condition \eqref{suffcond} is satisfied if $\tfrac{4}{3 \pi} h^{-1} e^{-hN} \leq  \frac{3}{16 \pi} h$ holds, i.e.,
\begin{equation} \label{1Dbound}
    N \geq 2 \frac{\left| \ln (\tfrac38 h)\right|}{h}.
\end{equation}
The factor $2$ corresponds to the $(d+1)\sqrt{d}$ term in \eqref{conditionN}. The sufficient condition \eqref{1Dbound} for positivity of $p_{h,N}$ can be improved by using another approach, which applies for $d=1$ but not for the general case. For this we directly study positivity of $p_{h,N}$ and avoid using a triangle inequality as in \eqref{suffcond}. A straightforward computation, based on $\cos(x)=\tfrac12(e^{ix}+e^{-ix})$ and with $r:=e^{-h}$, $z:=re^{ix}$, yields
\[
 2 \pi \,  p_{h,N}(x)= \frac{1-r^2 - \big(z^{N+1}  +\bar{z}^{N+1}\big)+ r^2\big(z^{N}  +\bar{z}^{N}\big)}{(1-z)(1-\bar{z})}.
\]
Since the denominator $(1-z)(1-\bar{z})=1-2 r \cos(x)+r^2 \geq (1-r)^2$ is strictly positive, the sign of $p_{h,N}$ is determined by the numerator. Note
\begin{align*}
 & 1-r^2 - \big(z^{N+1}  +\bar{z}^{N+1}\big)+ r^2\big(z^{N}  +\bar{z}^{N}\big) \\
 & = 1-r^2 -2 r^{N+1} \cos \big((N+1)x\big) + 2 r^{N+2} \cos(N x) \geq 1-r^2 -4 r^{N}.
\end{align*}
Hence,  a sufficient condition for $ \min_{x \in \T}p_{h,N}(x)\geq 0$ to hold is $r^N \leq \tfrac14(1-r^2)$, i.e., $N \geq h^{-1} \ln \big(\frac{4}{1-e^{-2h}}\big)$. Using $1-e^{-2h} \geq  2 h(1-h)$ we obtain the sufficient  condition
\begin{equation} \label{CFL}
  N \geq \frac{\left| \ln \big(\tfrac12 h(1-h)\big)\right|}{h},
\end{equation}
 which is (slightly) milder than the one in  \eqref{1Dbound}. In a numerical experiment we study the sharpness of the  sufficient condition \eqref{CFL}. The experiment is as follows. Define $\mu(h,N):=\min_{x \in [0,\pi]} p_{h,N}(x)$. We choose time steps $h=h_k=2^{-k}$, $k \in [2,9]$. For discrete $k$ values $k \in \{2,3, \ldots,9\}$ we numerically determine $N_{\rm crit}(k):=\max\{\, N\,|\, \mu(h_k,N)<0\,\}$, which is  the largest $N$ value for which $p_{h_k,N}(x) <0$ for at least one $x \in [0,\pi]$.  
The upper bound in \eqref{CFL} for $h=h_k$ is denoted by $U(k):= h_k^{-1}\left|\ln \big(\tfrac12 h_k (1-h_k)\big)\right|$ and the bound without the logarithmic term by $\tilde U(k):= h_k^{-1}=2^k$. From the estimate \eqref{CFL} it follows that $N_{\rm crit}(k) \leq U(k)$ holds. For better visualization we present the logarithm of these quantities in Fig.~\ref{FigNcritical}. 

These results show that the bound in \eqref{CFL} is (very) sharp (in this range of $h$ values) and are a strong indication that the logarithmic term cannot be deleted. 
We also conclude from this that for positivity of the discrete kernel, $p_{h,N}\geq 0$, a condition of the form $N \geq c_1 \frac{|\ln (c_2 h)|}{h}$, as in \eqref{conditionN} or in \eqref{CFL} (for $d=1$) is sharp. As mentioned above, this is a rather unfavorable condition and numerical experiments indicate that the method remains stable also if such a condition is violated, cf. Section~\ref{sec:numerics}.

We now explain why a condition of the form \eqref{conditionN} is in a certain sense natural in the framework of our  analysis.
For well-posedness and stability of the fully discrete thresholding scheme we need suitable control of $\||(p_{h,N}\ast u)(\cdot)|-1\|_{L^\infty} $.  In the semi-discrete method, for $u \in \Lip(\Td)$ with $|u|=1$ we have $\lim_{h \downarrow 0} \||(p_{h}\ast u)(\cdot)|-1\|_{L^\infty} =0$, cf. Lemma~\ref{lemest1dkernel}. In the fully discrete case  an analogous result can not hold unless a condition of the form $N \geq c h^{-\alpha}$ for some $\alpha > 0$ is satisfied. Below we make this more precise, cf. \eqref{CorA}. \begin{lemma} \label{lemsharpness}
 Consider $d=m=1$. Assume $N \leq h^{-\frac23 +\epsilon}$ for arbitrary $\epsilon > 0$ holds and take $\delta \in (0,1)$. There exists $u \in \Lip(\T,{\mathbb{S}^1})$ such that
 \begin{equation}
  |(p_{h,N}\ast u)(0)| \geq  \delta  \big( \frac{2}{\pi^2}  \ln N - 3 h^{\frac32 \epsilon}\big).
 \end{equation}
\end{lemma}
\begin{proof}
 The proof is constructive. We write $u=\begin{pmatrix} v \\ w \end{pmatrix}$ with $v,w:\T=[-\pi,\pi) \to \Bbb{R}$. Below we construct $v \in \Lip(\T)$ with $\|v\|_{L^\infty} = \delta < 1$. We define $w(x):=\sqrt{1-v(x)^2}$, hence $u \in \Lip(\T,{\mathbb{S}^1})$. Furthermore
 \begin{equation} \label{h7}
   |(p_{h,N}\ast u)(0)| \geq  |(p_{h,N} \ast v)(0)|
 \end{equation}
holds. Recall the discrete Dirichlet kernel $1+2 \sum_{k=1}^N \cos(k x)= \frac{\sin ( (N+\tfrac12)x)}{\sin (\tfrac12 x)}=:D_N(x)$ and thus, for given $v \in \Lip(\T)$:
\begin{align}   
     (p_{h,N}\ast v)(0) & = \frac{1}{2 \pi} \int_{-\pi}^{\pi}\big( 1+ 2 \sum_{k=1}^N e^{-hk} \cos (ky)\big)  v(y)\, dy \nonumber \\ & =
    \underbrace{ \frac{1}{2 \pi} \int_{- \pi}^{\pi} D_N(y) v(y) \, dy}_{\text{$I_1$}} + \underbrace{\frac{1}{\pi}\sum_{k=1}^N (e^{-hk} -1) \int_{- \pi}^{\pi} \cos(k y) v(y)\, dy }_{I_2}.\label{AA} 
\end{align}
We first consider $I_1$ and assume that $v(y)=v(-y)$ holds, hence, $I_1= \frac{1}{ \pi} \int_{0}^{\pi} D_N(y) v(y) \, dy$.
Recall the well-known estimate
\begin{equation} \label{Dirichletestimate}
 \frac{1}{ \pi} \int_{0}^{\pi} |D_N(y)| \, dy \geq \frac{4}{\pi^2} \ln N. 
\end{equation}
The zeros of $D_N$ in $[0,\pi]$ are denoted by $x_k=\frac{k}{N +\tfrac12} \pi$, $k=1,\ldots, N$, and the points in $[0,\pi]$ at which $D_N$ attains its extrema are denoted by $0=z_0 < z_1 < \ldots < z_N=\pi$, i.e., $D_N'(z_i)=0$. Note $D_N(z_i) > 0 $ for $i $ even and $D_N(z_i) <0$ for odd $i$. We define the continuous piecewise linear function $v$ on $[0,\pi]$ by $v(x_i)= 0$ for all $i$, $v(z_i)=1$ for even $i$, $v(z_i)=-1$ for odd $i$ and $v$ linear on all intervals $[z_{i-1},x_i]$, $[x_i,z_{i}]$. Consider $v$ on one interval $I_i:=[x_i,z_i]$ with $i$ even. Then $D_N \geq 0$ and $D_N' \geq 0$ on $I_i$. Define $F(x):=\int_{x_i}^x D_N(y)\, dy$, $x \in I_i$. Using the trapezoidal rule, $F(x_i)=0$ and $F'' >0$ on $I_i$ we obtain 
\[
  \int_{x_i}^{z_i} F(y)\, dy \leq \tfrac12(z_i-x_i) \big(F(x_i)+F(z_i)\big) = \tfrac12(z_i-x_i) \int_{x_i}^{z_i} D_N(y)\, dy.
\]
Using this in combination with partial integration yields
\[ \begin{split}
  \int_{x_i}^{z_i} D_N(y) v(y)\, dy & = \frac{1}{z_i-x_i} \int_{x_i}^{z_i} D_N(y) (y-x_i) \, dy =F(z_i)-\frac{1}{z_i-x_i} \int_{x_i}^{z_i} F(y) \, dy  \\ & \geq \tfrac12 \int_{x_i}^{z_i} D_N(y) \, dy= \tfrac12 \int_{x_i}^{z_i} |D_N(y)| \, dy.
\end{split} \]
The same argument can be applied on each of the subintervals and combining this with \eqref{Dirichletestimate} yields
\[
  I_1 = \frac{1}{\pi} \int_{0}^{\pi} D_N(y) v(y)\, dy \geq \frac{1}{2 \pi }\int_{0}^{\pi} | D_N(y)| \, dy\geq \frac{2}{\pi^2} \ln N.  
\]
We now choose $\delta \in (0,1)$ and replace $v$ by $\delta v$, hence, $v \in\Lip(\T)$ and $\|v\|_{L^\infty} = \delta <1$. We extend $v$ on $[-\pi,0)$ by $v(-y)=v(y)$ and thus obtain 
\begin{equation} \label{AA3}I_1= \frac{1}{\pi} \int_{0}^{\pi} D_N(y) v(y)\, dy \geq \frac{2 \delta}{\pi^2} \ln N.\end{equation}
\\
We now consider the term $I_2$.
We represent $v$ in the Fourier basis
$v(y) = a_0/2 + \sum_{k\geq 1} (a_k \cos(ky) + b_k \sin(ky))$ with $a_k = \frac{1}{\pi} \int_{-\pi}^\pi \cos(ky) v(y) dy$. 
Using $\|v\|_{L^\infty}=\delta$ we obtain 
\[
 \sum_{k=1}^\infty a_k^2  \leq \frac{1}{\pi}\int_{-\pi}^{\pi} |v(y)|^2 dy \leq 2 \delta^2. 
\]
Combining this with $|1-e^{-hk}| \leq hk $ and $N \leq h^{-\frac23 +\epsilon}$ yields
\begin{align*}
	|I_2| \leq h\sum_{k=1}^N k |a_k| \leq h	 \left(\sum_{k=1}^N k^2 \right)^{\frac12}  \left( \sum_{k=1}^N |a_k|^2 \right)^{\frac12}
	\leq   h \big( \tfrac13(N+1)^3\big)^\frac12 \sqrt{2} \, \delta \leq 3 h  N^{\frac32} \delta \leq 3 h^{\frac32 \epsilon} 
	\delta,
\end{align*}
which completes the proof. 
\end{proof}
\ \\
The result in this lemma shows that if $N \leq h^{-\frac23 +\epsilon}$, with an arbitrary $\epsilon > 0$, there exists $u \in \Lip(\T)$ with $|u|=1$ and
\begin{equation} \label{CorA}
 \liminf_{h \downarrow 0} \||(p_{h,N}\ast u)(\cdot)|-1\|_{L^\infty} \geq \tfrac{2}{\pi^2} \ln N,
\end{equation}
which means that the values $|(p_{h,N}\ast u)(x)|$, $x \in \T$, can be arbitrary far from 1.

In Lemma~\ref{lemlowerdiscrete} there is a very specific control of $ \||(p_{h,N}\ast u)(\cdot)| -1\|_{L^\infty}$ for $h \downarrow 0$, namely of the form
\begin{equation} \label{specific}
  \||(p_{h,N}\ast u)(\cdot)|-1\|_{L^\infty}  \leq c h \|u\|_{\Lip},  \quad u \in \Lip(\Td \to \Ss),
\end{equation}
with a constant $c$ independent of $N$ and $h$.  
Related to this we have the following observation. 
\begin{lemma} \label{RemNecessary}
 Consider $d=1$, $m=1$. A neccesary condition for \eqref{specific} to hold uniformly in $h$ and $N$, is $N \geq c h^{-1}$.
 \end{lemma}
 \begin{proof} Consider $u(x):=( \cos((N+1)x), \sin((N+1)x))$, i.e., $|u|=1$, $P_N u=0$ and $\|u\|_\Lip \sim N$.  Hence, $p_{h,N}\ast u=p_{h}\ast P_N u=0$ and the estimate \eqref{specific} implies $0 \geq 1-c N h$, i.e., $ N \geq c h^{-1}$. 
\end{proof}
Note that the function $u$ used in the proof above is a stationary solution of the half harmonic map heat flow problem. 

\subsection{Convergence analysis of the fully discrete thresholding scheme} \label{subsectconv2}
 Along the same lines as in Section~\ref{secconvergence} we derive a discretization error estimate for the fully discrete thresholding scheme \eqref{thresholdingdiscrete}. 
\begin{theorem} \label{Thmconvergencediscrete}
 We assume that the half-harmonic map heat flow problem \eqref{eq:harmonic} has a  sufficiently smooth solution $u$, and write $u(t_n):=u(nh,\cdot)$. In particular $ u \in C^0\big([0,T]; C^p(\Td)\big) \cap C^2\big([0,T]; C(\Td)\big)$, for  a $p \geq 2$. Let the assumptions of Theorem~\ref{thmstabilitydiscrete} be satisfied. For the iterates $u^n_N$ of the scheme \eqref{thresholdingdiscrete} the error estimate
 \begin{equation} \label{errestimateII}
  \|u^n_N - u(t_n)\|_{L^2} \leq C ( h +  N^{-(p-1)})  , \quad 0\leq n \leq M,
 \end{equation}
holds for $h$ sufficiently small and with a constant $C$ that is independent of $h$ and $N$, but depends on the stability constant $C_{\rm stab}$ and on derivatives of $u$.  
\end{theorem}
\begin{proof} Theorem~\ref{thmstabilitydiscrete} implies that the iterates $u^n_N$, $0 \leq n \leq M$, are well-defined.
For the solution $u$ of the continuous problem we have, cf. \eqref{Err1}, 
\begin{equation} \label{Err1A}
   u(t_{n+1}) = \Pi\big(p_h \ast u(t_n) \big) + \mathcal{O}(h^2).
\end{equation}
Set  $e_n := \|u_N^n - u(t_n)\|_{L^2}$. Subtracting \eqref{thresholdingdiscrete}  from \eqref{Err1A}  yields
 \begin{align*}
    e_{n+1} & = \|\Pi(p_{h,N}\ast u_N^n) - u(t_{n+1})\|_{L^2} \leq \|\Pi(p_{h,N}\ast u_N^n) - \Pi\big(p_h \ast u(t_n) \big) \|_{L^2}+ \mathcal{O}(h^2) \\
    & \leq 
    \underbrace{\|\Pi(p_{h,N} \ast  u_N^n)
      - \Pi(p_{h,N} \ast  u(t_n))\|_{L^2}}_{\text{stability term}}
    +
    \underbrace{\|\Pi(p_{h,N} \ast  u(t_n))
      - \Pi(p_h \ast u(t_n))\|_{L^2}}_{\text{approximation error}}+ \mathcal{O}(h^2).
\end{align*}
\textit{Stability term.} 
From Theorem~\ref{thmstabilitydiscrete} and Lemma~\ref{lemlowerdiscrete} we obtain $\max_{x \in \Td}|(p_{h,N} \ast u_N^n)(x)|^{-1} \leq 1+c_s C_{\rm stab}  h$, provided $h$ sufficiently small.  With that lemma it also follows  that  for $h$ sufficiently small we have $\max_{x \in \Td}|(p_{h,N} \ast u(t_n))(x)|^{-1} \leq 1+ c h$.  From the Fourier expansion  of the discrete kernel $p_{h,N}$ it follows that $\|p_{h,N} \ast v\|_{L^2} \leq \|v\|_{L^2}$ holds.  Combining this with Lemma~\ref{lemPi} 
yields
  \[ \begin{split}
     \|\Pi(p_{h,N} \ast  u_N^n)
      - \Pi(p_{h,N} \ast  u(t_n))\|_{L^2} & \leq (1+Ch)\|p_{h,N} \ast (u_N^n -u(t_n))\|_{L^2} 
    \leq (1+Ch)\,e_n.
  \end{split} \]  
  \textit{Approximation error.} As in the proof of Theorem~\ref{Thmconvergence} we have $\max_{x \in \Td}|(p_{h} \ast u(t_n))(x)|^{-1} \leq 1+ c h$ for $h$ sufficiently small. 
  By Lemma~\ref{lemPi} we then obtain, using the regularity assumption on $u$, 
  \begin{align*}
   \|\Pi(p_{h,N} \ast  u(t_n))
      - \Pi(p_h \ast u(t_n))\|_{L^2} & \leq (1+ch)\|p_{h,N} \ast  u(t_n)- p_h \ast u(t_n)\|_{L^2} \\
      & = (1+ch)\|p_h \ast P_N u(t_n) - p_h \ast u(t_n)\|_{L^2} \\ & =(1+ch)\big\|p_h \ast \big( P_N u(t_n) -  u(t_n)\big)\big\|_{L^2} \\
      & \leq (1+ch) \big\| P_N u(t_n) -  u(t_n)\big\|_{L^2} \leq c N^{-p}.
  \end{align*}
  For the error $e_n$ we thus obtain a recursion 
\begin{equation} \label{recursionA}
  e_{n+1} \leq (1+ch) e_n + ch^2 + cN^{-p},
\end{equation}
with constants $c$ independent of $N$ and $h$. We use assumption \eqref{conditionN}, which implies $N^{-1} \leq ch$. Thus $ e_{n+1} \leq (1+ch) e_n + ch (h + cN^{-(p-1)})$. 
Applying a standard recursive argument and using $e_0= \|u_0 - P_N u_0\|_{L^2} \leq c N^{-p}$ we obtain 
\eqref{errestimateII}.  
\end{proof}
\begin{remark} \rm We comment on the recursion in \eqref{recursionA}. Recursive application, without using assumption \eqref{conditionN}, leads to the error bound $e_n \leq e_0+ ch + ch^{-1}N^{-p}$. Hence there is a blow up with factor $h^{-1}$ of the approximation error. We explain why, in our setting based on consistency and stability, this blow up can not be avoided. 
 Recall that the time discretization is based on the result in Lemma~\ref{lemmApprox}, which means that for the exact solution we have the relation 
 \[
  \frac{u(t_{n+1})-u(t_n)}{h} = \frac{1}{h}\big(\Pi(p_h \ast u(t_n)) - u(t_n)\big) + \mathcal{O}(h).
 \]
In the fully discrete problem the kernel  $p_h$ is replaced by $p_{h,N}$, which introduces a spatial approximation error of size $\mathcal{O}(N^{-p})$. If we rewrite the fully discrete method as $u_N^{n+1}- u_N^n=\Pi(p_{h,N}\ast u_N^h) - u_N^n$ it is clear that by substitution of the continuous solution in the discrete method one obtains an consistency error of order $ \mathcal{O}(h^2) + \mathcal{O}(N^{-p})$, which agrees with \eqref{recursionA}. 
\end{remark}

\section{Numerical experiments}
\label{sec:numerics}

In this section we numerically study a variant of the thresholding scheme \eqref{thresholdingdiscrete}. 
 The code for the numerical experiments presented  below can be found in \cite{NguyenHHMHFCode}.

\subsection{Implementation aspects of the thresholding scheme} \label{Secimplementation}
We discuss a few  implementation aspects of the thresholding scheme for the half harmonic map heat flow problem \eqref{eq:HHMHF}.
To implement the thresholding operator $u^{n-1} \mapsto u^n = \frac{P_h * u^{n-1}}{|P_h * u^{n-1}|}$, we have to compute the convolution $P_h * u^{n-1}$ numerically. For an efficient implementation we use the complex Fourier space on $[-\pi,\pi)^d$.  For some odd $N \in \mathbb{N}$
the (complex) Fourier transform with $\mathbf{k} \in \left\{-\tfrac{N-1}{2},\ldots,\tfrac{N-1}{2}\right\}^d$ is
\begin{align*}
	\widehat{P}_{N,h}( \mathbf{k} ) = e^{- |\mathbf{k}|  h}, \quad |\mathbf{k}|=\sqrt{k_1^2+\cdots+k_d^2}.
\end{align*}
In the implementation we replace the Fourier transform for obtaining the coefficients in a (finite) Fourier basis by the \emph{discrete} Fourier transform, which then allows the use of the very efficient FFT. This discrete approximation of the exact Fourier transform can be interpreted as the approximation of the integral for a Fourier coefficient by a suitable quadrature. Another interpretation  is that the projection $P_N$ onto the Fourier space $U_N$, used in the fully discrete scheme \eqref{thresholdingdiscrete}, is replaced by a suitable trigonometric interpolation $I_N$. From the literature it is well-known that  even under mild smoothness assumptions on $u$ this approximation
procedure  works well, in the sense that the approximation quality of $I_Nu$ is essentially the same as of $P_Nu$, cf. \cite{Epstein2005,EhlerEtal2026}.
For the discrete Fourier transform we introduce the grid
\begin{align*}
x_{\mathbf j} = \left(-\pi + \tfrac{2\pi j_1}{N},\ldots,-\pi + \tfrac{2\pi j_d}{N}\right) \in [-\pi,\pi)^d, \quad \mathbf{j}=(j_1,\ldots,j_d) \in \left\{0,\ldots,N-1\right\}^d.
\end{align*}
We restrict to $N=2L+1$ for some $L \in \mathbb{N}$.
We use the notation $u_N := \left(u(x_{\mathbf{j}})\right)_{\mathbf{j}\in \left\{0,\ldots,N-1\right\}^d} \in \left(\mathbb{R}^{m+1}\right)^{N^d}$,
$(u*v)_N := \left((u*v)(x_{\mathbf{j}} )\right)_{\mathbf{j} \in \left\{0,\ldots,N-1\right\}^d}$ and
note that
\begin{align*}
	(u*v)_N \approx FFT_d^{-1}\left(FFT_d(u_N)\cdot FFT_d(v_N)\right)
\end{align*}
where $FFT_d$ denotes the $d$-dimensional fast Fourier transform applied seperately to each component and $\cdot$ is a pointwise multiplication in Fourier space.
The normalization step in the denominator of the thresholding operator is done pointwise at each grid point. 
In summary the algorithm that we use has the following simple structure:
\begin{algorithm}[ht!]
	\caption{Thresholding scheme for $d$-dimensional half harmonic map heat flow}
	\begin{algorithmic}[1]
		\State \textbf{Input:} Initial data 
		$u_N^0=u_0 : [-\pi,\pi)^d \to \mathbb{S}^{m}$, 
		$2\pi$-periodic in each coordinate. 
		Time step $h>0$, end time $T>0$ with $Mh=T$, 
		some $N \in \mathbb{N}$, and equidistant grid points $\left\{ x_{\mathbf j} : \mathbf j \in \{0,\ldots,N-1\}^d \right\}
		\subset [-\pi,\pi)^d $
		\For{$n=1,2,\dots,M$}
		\State $v^n \gets FFT_d^{-1}\left(\widehat P_{N,h} \cdot FFT_d(u_N^{n-1})\right)$
		\For{$\mathbf j\in \{0,\dots,N-1\}^d$}
		\State $u_N^n(x_{\mathbf j}) \gets \frac{v^n(x_{\mathbf j})} {\left|v^n(x_{\mathbf j})\right|}$
		\EndFor
		\EndFor
	\end{algorithmic}
	\label{alg:HHMHF_MBO_Impl_dDim}
\end{algorithm}

Algorithm \ref{alg:HHMHF_MBO_Impl_dDim} returns discrete values $u_N^n(x_{\mathbf j})$ at grid points. Using $FFT_d$ we determine  the corresponding real trigonometric interpolation $\hat{u}_N^n \in U_N$  such that  $\hat{u}_N^n(x_{\mathbf{j}})=u_N^n(x_{\mathbf{j}}) $ for every $\mathbf{j} \in \{ 0,\hdots,N-1 \}^d$. For this $\hat{u}_N^n$  the fractional energy and the $L^2$-norm are easy to determine. 
For the former we have 
\[ E(\hat{u}^n_N)=\frac{1}{2}\int_{\Td} \left((-\Delta)^{\frac{1}{4}} \hat{u}^n_N \right)^2 \mathrm{d}x = \frac{1}{2} \int_{\Td} \langle (-\Delta)^{\frac{1}{2}} \hat{u}^n_N, \hat{u}^n_N \rangle \mathrm{d}x,
\]
which can  be determined efficiently based on the representation of $\hat{u}^n_N$ in the Fourier basis and the fact that the application of $(-\Delta)^{\frac{1}{2}}$ in the Fourier basis is simply a Fourier multiplier $|k|$, with $k \in \Bbb{Z}^d$, $\|k\|_\infty \leq N$.

\subsection{Computing a reference solution} \label{secReference}
Since interesting half-harmonic map heat flow problems with a known analytical solution are not available, for computing errors we need a sufficiently accurate numerical approximation of the exact solution. For this we apply the usual approach, namely use Algorithm~\ref{alg:HHMHF_MBO_Impl_dDim} with  sufficiently large values for $M$ and $N$. This results in a reference solution that we denote by $u^{\text{ref1}}$. As an extra validation of this approach, for the case $d=1$ we implemented a different discretization method for the half-harmonic map heat flow problem \eqref{eq:harmonic}.
For this we use a spectral variant of a technique that is well-known for the discretization of the Landau-Lifshitz-Gilbert equation and the  harmonic map heat flow problem \cite{Alouges2008FEMLL,AlougesJaisson06,KovacsLuebich}. In this approach the unit length constraint is reformulated as an orthogonality condition between the solution and its time derivative. We outline this method in the Appendix. Using this method we obtain another reference solution, denoted by $u^{\text{ref2}}$.

\subsection{Numerical results} \label{sec:Numerical_exp_Thresholding}

\begin{figure}[ht!]
	\centering
	\includegraphics[width=0.8\textwidth]{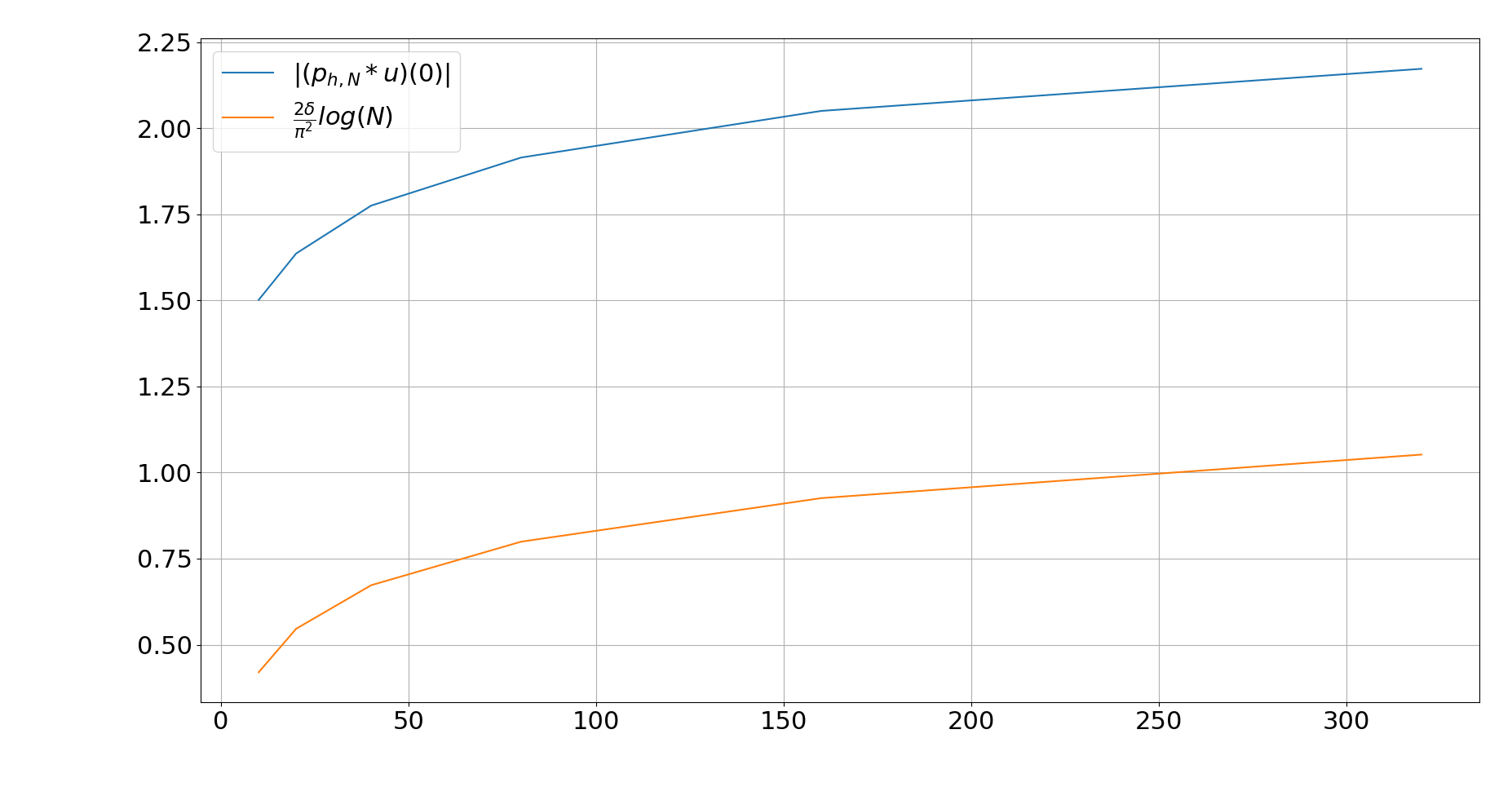}
	\caption{One discrete convolution step $p_{h,N} \ast u$ with $h=10^{-4}$, $N \in \left\{10,20,40,80,160,320\right\}$ and $u$ as constructed in the proof of Lemma \ref{lemsharpness}.}
	\label{fig:stab_lemma}
\end{figure}

\paragraph{Stability}
In our analysis the condition \eqref{conditionN}, i.e., $N \gtrsim h^{-1}$ plays a key role. 
Extensive numerical studies reveal that the algorithm remains stable also if this condition is (severely) violated. 
We give one example of such a numerical experiment.
We consider a Lipschitz function $u = ( v,\sqrt{1-v^2})$ as constructed in the proof of Lemma~\ref{lemsharpness}, i.e., $v$ is a piecewise linear function with alternating extreme values $1$ and $-1$ at approximately $N$ (almost) equidistant points. We replace $v$ by $\delta v$, with $\delta =0.9$ (to guarantee that $u$ is Lipschitz). We apply one discrete convolution step $p_{h,N}\ast u$ with $h=10^{-4}$ and $N \in \left\{10,20,40,80,160,320\right\}$. In Figure \ref{fig:stab_lemma} we show  $|(p_{h,N}\ast u)(0)|$ for varying $N$. As predicted by  the  result of Lemma \ref{lemsharpness} we observe a logarithmic growth as a function of $N$. In particular, for this example we do not have $\lim_{h \downarrow 0}\|| (p_{h,N}\ast u)(\cdot)|-1\|_{L^\infty} =0$.  Hence the  estimate \eqref{estimateK1} (with $p_h$ replaced by $p_{h,N}$), that  is essential in our discrete stability analysis, is severely violated.  

\begin{figure}[ht!]
	\centering
	\includegraphics[width=0.8\textwidth]{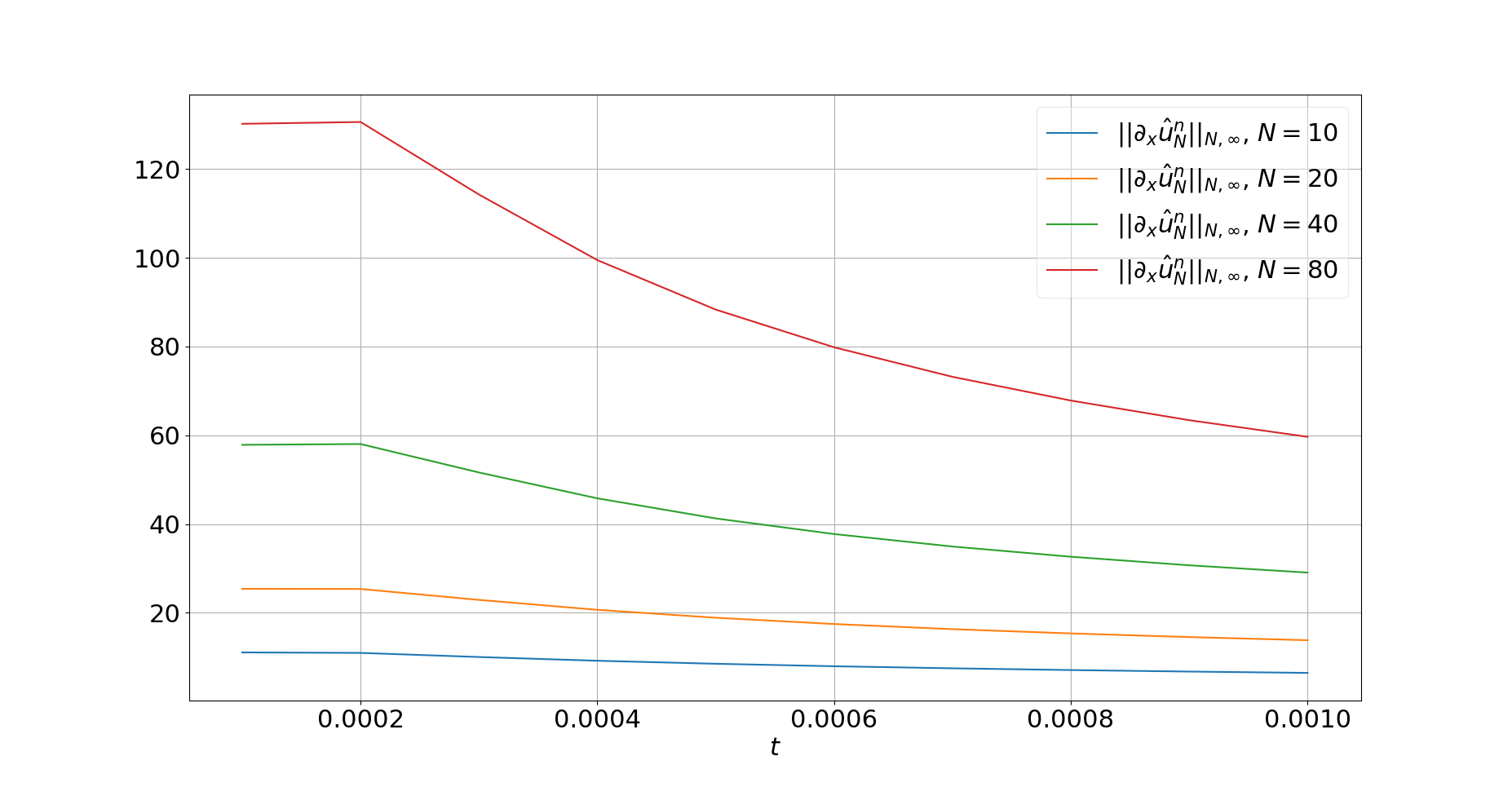}
	\caption{Algorithm \ref{alg:HHMHF_MBO_Impl_dDim} with initial condition $u_0$,   $h=10^{-4}, M=10$.}
	\label{fig:stab_lemma_lipschitz}
\end{figure}

We apply the discrete thresholding iteration with the function $u_0=u$ as initialization. Since our stability analysis is in the $C^{0,1}$ (semi-)norm we are interested in this norm for the resulting iterands $u_N^n$, $n=1, \ldots, M$. 
As measure for this norm we use $\norm{f}_{N,\infty} :=	\max_{j=0,\ldots,N-1} |\partial_x f(x_j)|$, 
for  $f \in C^1([-\pi, \pi),\mathbb{R}^2)$. \\
For varying $N \in \left\{10,20,40,80 \right\}$ we perform ten time steps ($M=10$) with time step $h=10^{-4}$. The result is shown in Figure~\ref{fig:stab_lemma_lipschitz}.

The larger norm values for increasing $N$ are due to the stronger oscillation in $u_0$. We observe a very stable decreasing norm as a function of time. In this (rather extreme) example, just as in many other testcases, there is no unstable behaviour, although condition \eqref{conditionN} is severely violated. A heuristic explanation for this might be that ranges of negative values of the discrete kernel (that occur if condition \eqref{conditionN} is violated) have a significant amplification  effect mainly on high frequency components. These, however, are strongly damped by the $\exp (-t (-\Delta)^\frac12)$ operator.

\begin{figure}[ht!]
	\centering
	\includegraphics[width=0.8\textwidth]{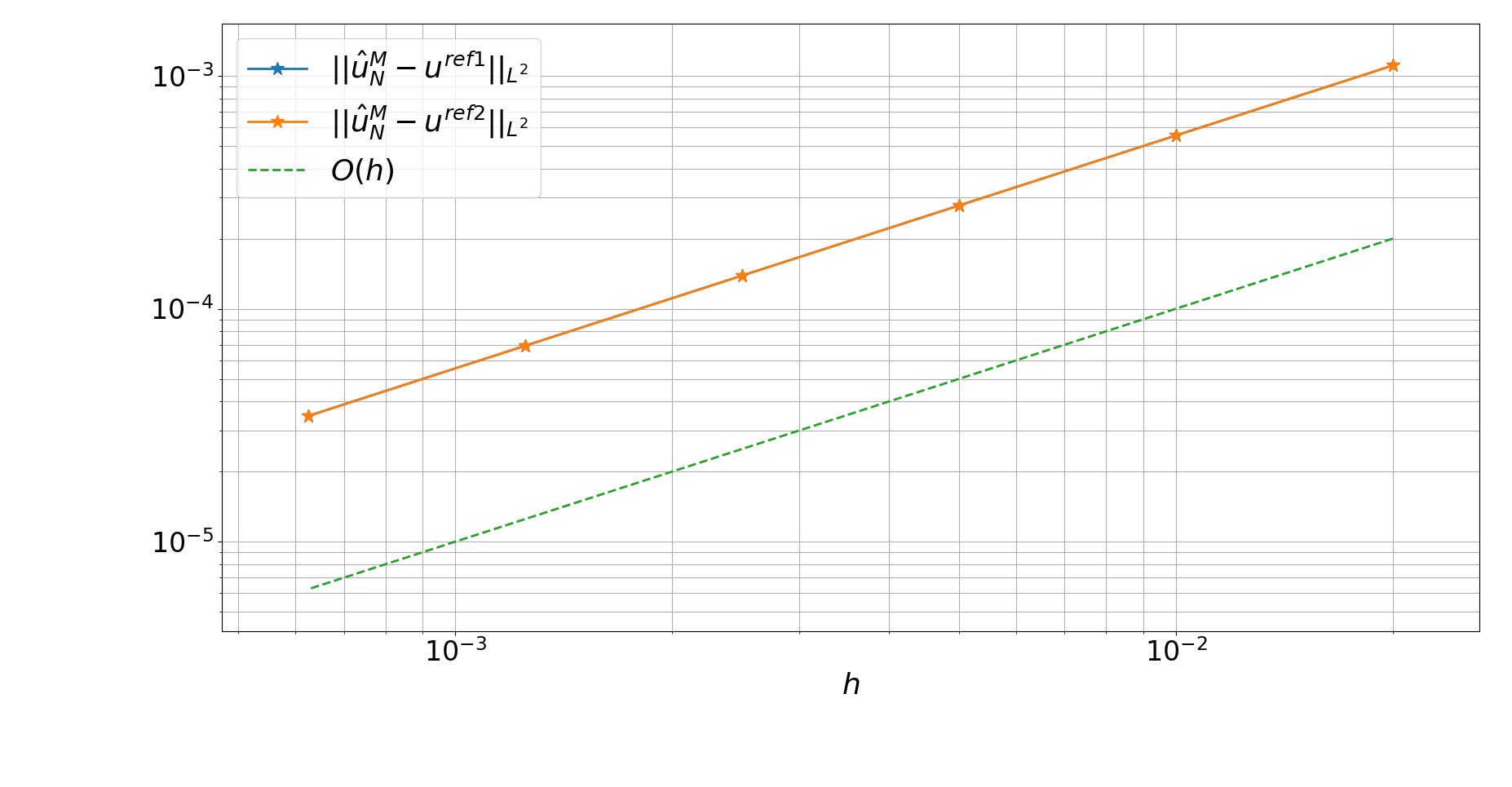}
	\caption{Error for Algorithm \ref{alg:HHMHF_MBO_Impl_dDim} for $d=1$. Fixed $N=2^{5}$, $T=0.1$, and initial condition \eqref{eq:conv_1d_ini_cond}}
	\label{fig:HHMHF_MBO_conv_timestep}
\end{figure}

\begin{figure}[ht!]
	\centering
	\includegraphics[width=0.8\textwidth]{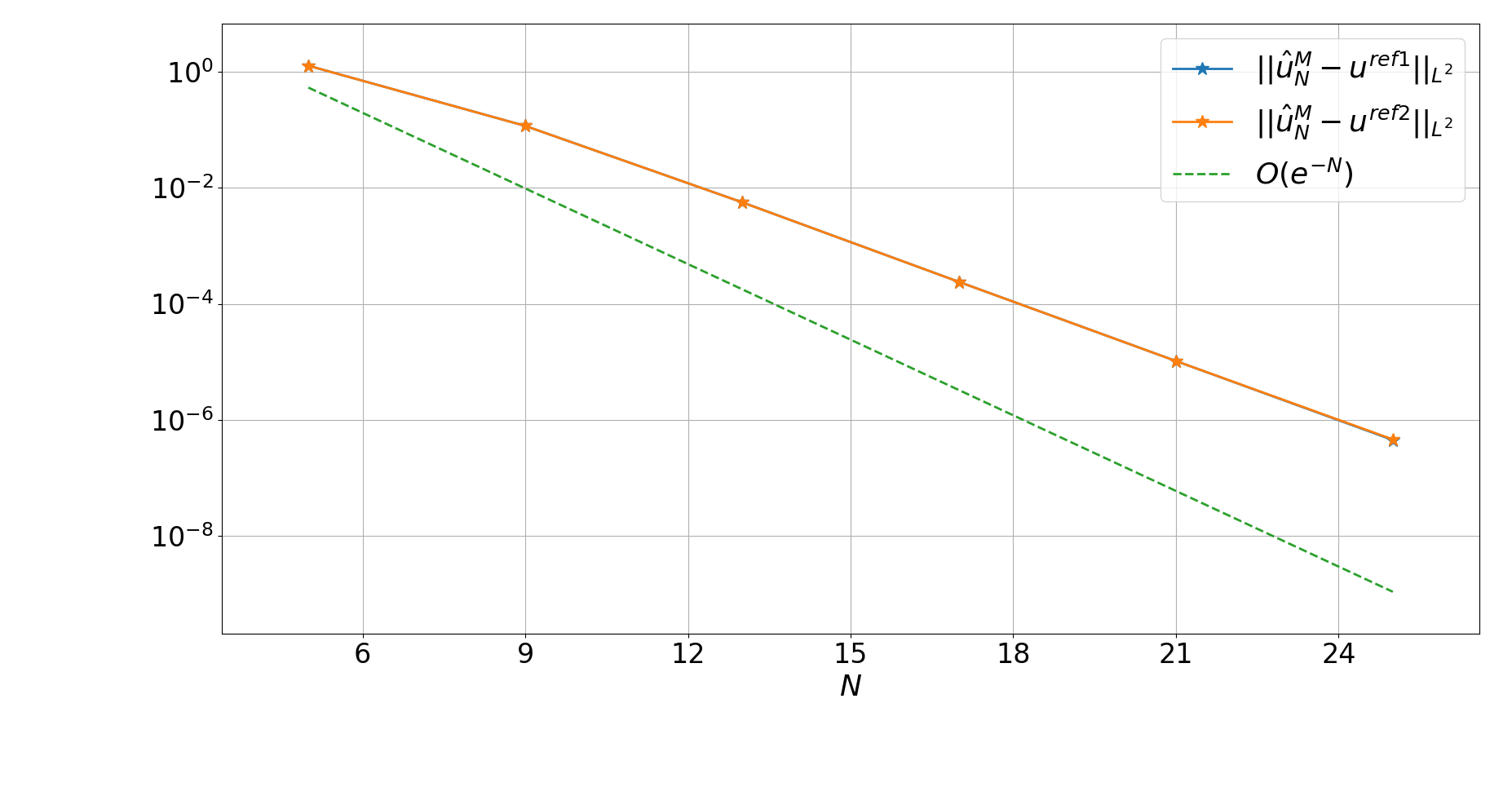}
	\caption{Error for Algorithm \ref{alg:HHMHF_MBO_Impl_dDim} for $d=1$. Fixed $h=10^{-6}$, $T=0.1$, and initial condition \eqref{eq:conv_1d_ini_cond}}
	\label{fig:HHMHF_MBO_conv_discrPnts}
\end{figure}

\begin{figure}[ht!]
	\centering
	\includegraphics[width=0.8\textwidth]{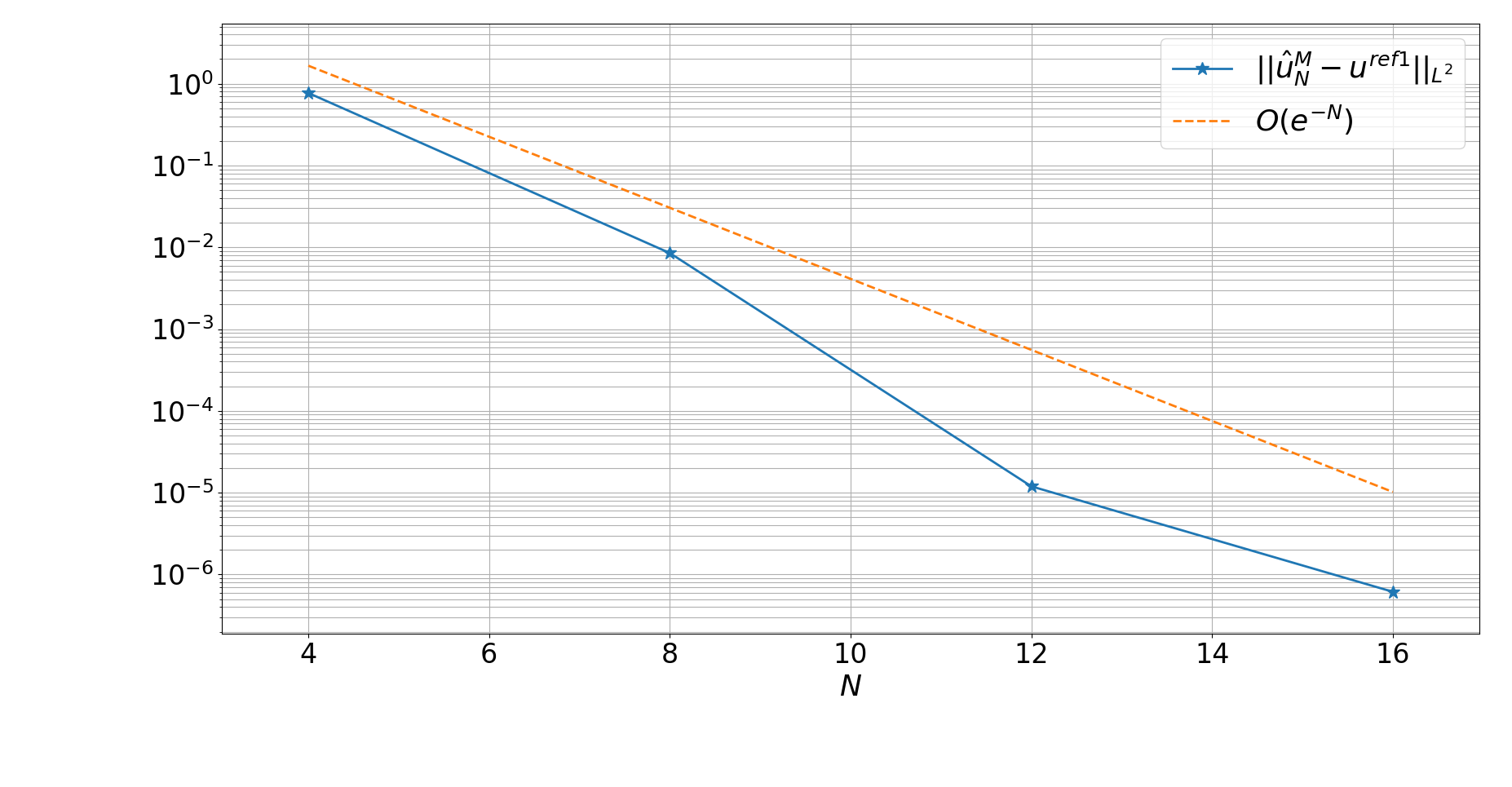}
	\caption{Error for Algorithm \ref{alg:HHMHF_MBO_Impl_dDim} for $d=2$. Fixed $h=10^{-6}$, $T=0.1$, and for initial condition \eqref{eq:conv_2d_ini_cond}}
	\label{fig:HHMHF_MBO_conv_discrPnts_2d}
\end{figure}

\paragraph{Rates of convergence}
For $d=1$ we take the initial  condition
\begin{align}
	u^0(x) =\begin{pmatrix}
		\cos(2\sin(x)) \\
		\sin(2\sin(x))
	\end{pmatrix} \label{eq:conv_1d_ini_cond}
\end{align}
and determine reference solutions $u^{\text{ref1}}$ and $u^{\text{ref2}}$   as explained in Section~\ref{secReference}. For $d=2$  we take  initial condition
\begin{align}
	u^0(x_1,x_2) =\begin{pmatrix}
		\cos(\sin(x_1)\sin(x_2)) \\
		\sin(\sin(x_1)\sin(x_2))
	\end{pmatrix}. \label{eq:conv_2d_ini_cond}
\end{align}
and use $u^{\text{ref}}=u^{\text{ref1}}$.
For $d=1$ we use $N=65$ and a sufficiently small time step in Algorithm \ref{alg:HHMHF_MBO_Impl_dDim} for computing the reference solution $u^{\text{ref1}}$.
For $u^{\text{ref2}}$ we use the method \eqref{eq:HHMHF_tangential}-\eqref{eq:HHMHF_update}  with $k=32$ and a sufficiently small time step. The number of grid points $N$, which corresponds to the highest frequency (cf. \eqref{Fourierspace}), in the thresholding method and the number of Fourier modes $k$ in the spectral reference method are chosen such that $N=2k+1$, so that both discretizations resolve the same frequency range. For the numerical convergence with respect to the time step, we fix the number of grid points $N=65$ and vary $h$ in Algorithm \ref{alg:HHMHF_MBO_Impl_dDim} with end time $T=0.1$. For the numerical convergence with respect to the number of grid points $N$, we fix the time step $h=10^{-6}$ and vary $N$ in Algorithm \ref{alg:HHMHF_MBO_Impl_dDim}.  The error $\lVert \hat{u}_N^{M} - u^{\text{ref}} \rVert_{L^2}$ is computed in the last time step $M$. Results for $d=1$ are presented in Figures~~\ref{fig:HHMHF_MBO_conv_timestep}-\ref{fig:HHMHF_MBO_conv_discrPnts} and for $d=2$ in Figure~\ref{fig:HHMHF_MBO_conv_discrPnts_2d}.

Note that for $d=1$ the errors are the same for both reference solutions. 
In Figure~\ref{fig:HHMHF_MBO_conv_timestep} we observe the expected first order convergence in $h$. Figures~\ref{fig:HHMHF_MBO_conv_discrPnts} and \ref{fig:HHMHF_MBO_conv_discrPnts_2d} show exponential convergence with respect to $N$ for $d=1$ and $d=2$. 

\begin{figure}[ht!]
	\centering
	\includegraphics[width=0.8\textwidth]{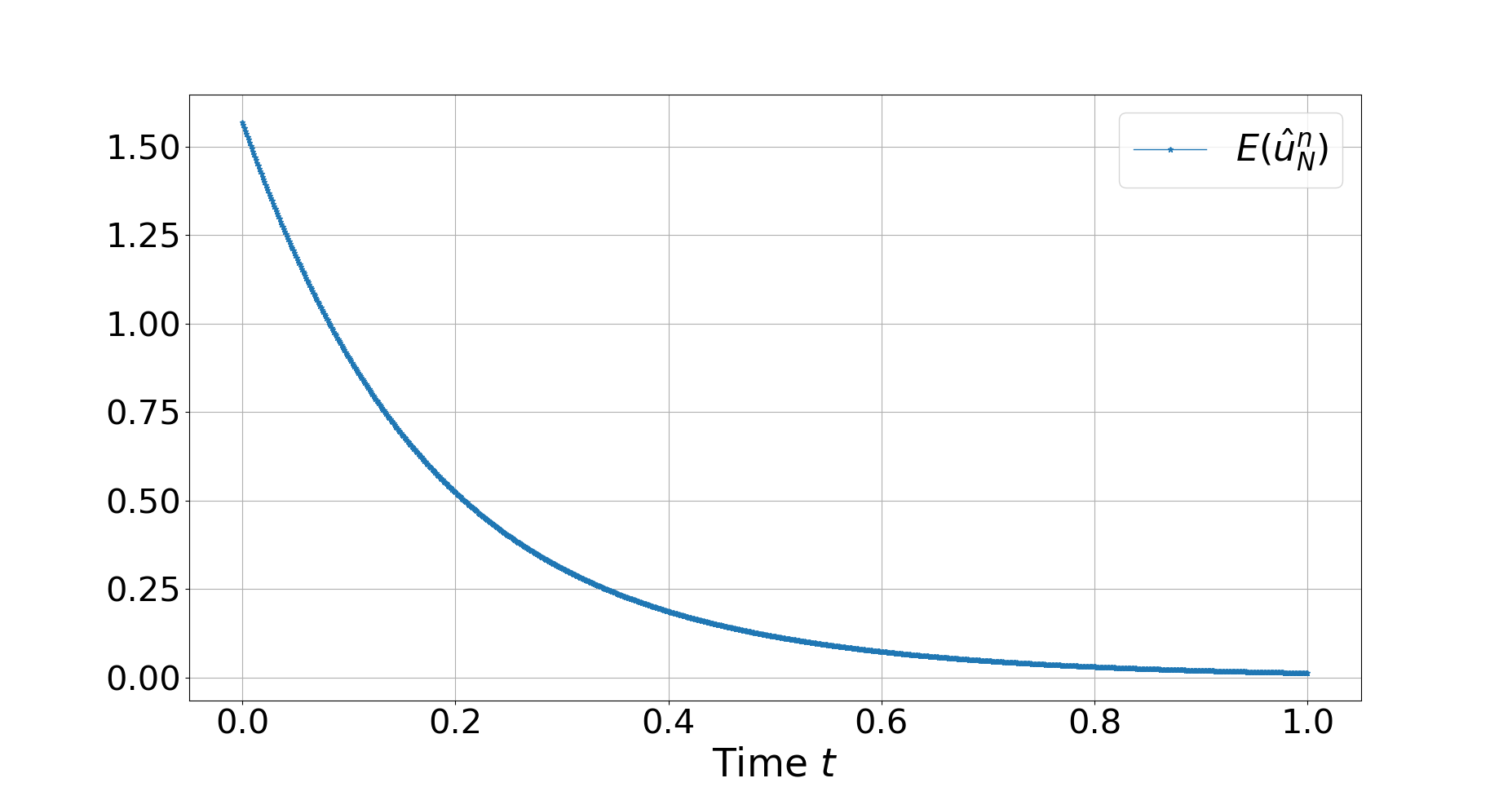}
	\caption{Energy of trigonometric interpolation  of  $u^n$ determined by  Algorithm \ref{alg:HHMHF_MBO_Impl_dDim}, with $d=1,h=10^{-3}, N= 17$ and initial condition \eqref{eq:conv_1d_ini_cond}}
	\label{fig:plot_energy_thresholding}
\end{figure}

\begin{figure}[ht!]
	\centering
	\includegraphics[width=0.8\textwidth]{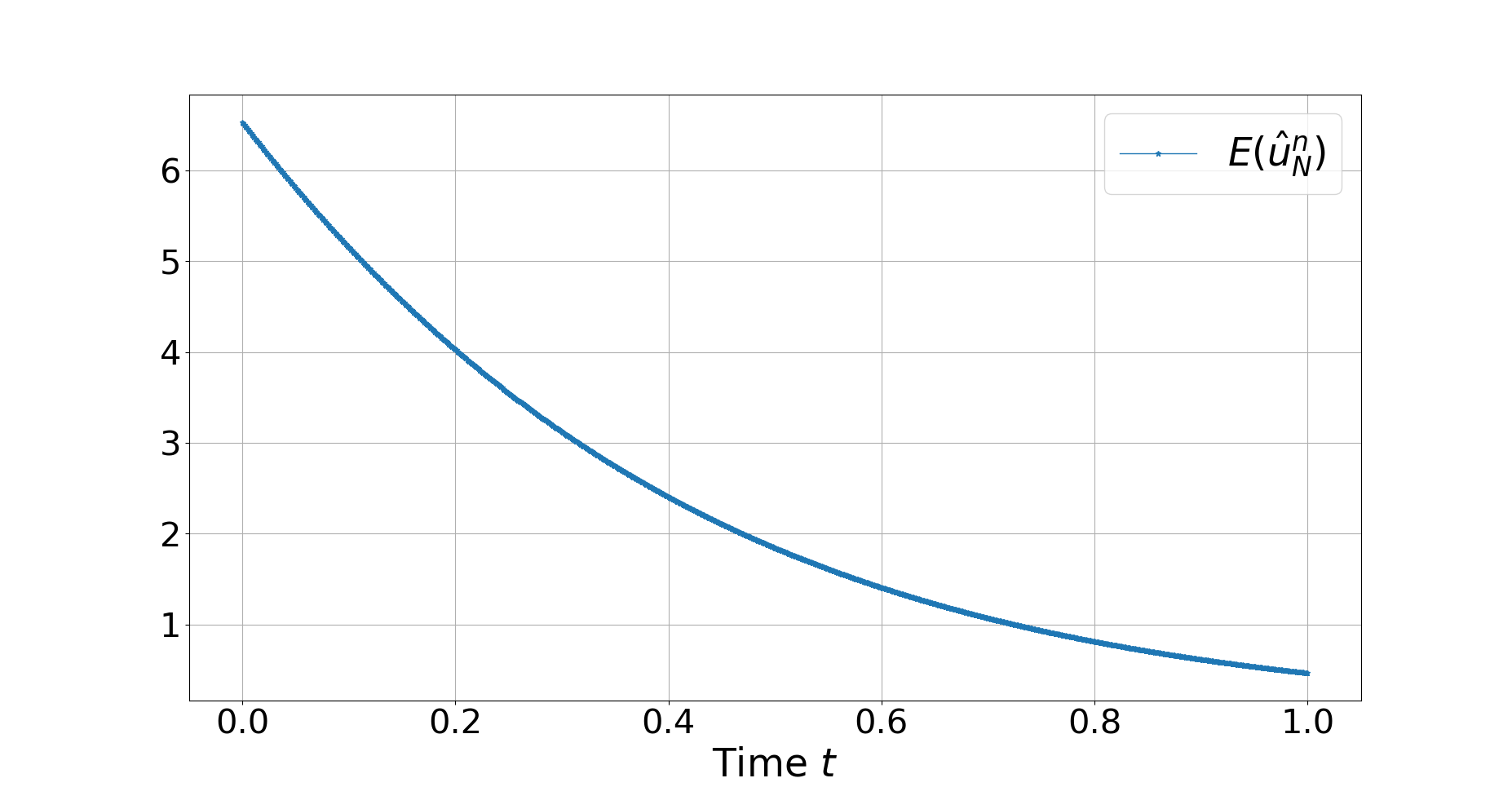}
	\caption{Energy of trigonometric interpolation  of  $u^n$ determined by  Algorithm \ref{alg:HHMHF_MBO_Impl_dDim}, with $d=2,h=10^{-3}, N= 17$ and initial condition \eqref{eq:conv_2d_ini_cond}}
	\label{fig:plot_energy_thresholding_2d}
\end{figure}

We finally illustrate the smooth energy decrease of the  solution of Algorithm \ref{alg:HHMHF_MBO_Impl_dDim}.
The half harmonic map heat flow problem has a corresponding energy functional given in \eqref{eq:halfdirichlet}.
The energy of $u^n$ can be approximated by the energy $E(\hat{u}^n_N)$ which can be easily computed due to the spectral basis of the trigonometric interpolation. Figures~\ref{fig:plot_energy_thresholding} and \ref{fig:plot_energy_thresholding_2d} show  $E(\hat{u}^n_N)$ with respect to time for the one- and two-dimensional cases, respectively. In both, we observe a strictly decreasing energy with respect to time. 

\section{Appendix} \label{sec:appendix}  We  outline the alternative method used for computing a reference solution for the case $d=1$. 
In this method the treatment of the constraint $|u|=1$ is based on the following elementary observation. From
\begin{align*}
  \tfrac{1}{2} \partial_t \left(\left| {u} \right|^2\right) = \partial_t {u} \cdot {u}
\end{align*}
it follows that  if the initial condition ${u}^0$ satisfies $|{u}^0|=1$ on $\mathbb{S}^1$ then the solution ${u}$ satisfies the unit length constraint $|{u}(t,\cdot)|=1$ on $\mathbb{S}^1$ for $t \in [0,T]$ iff $\partial_t {u} \cdot {u} =0$ on $[0,T] \times \mathbb{S}^1$.
In  \cite{Alouges2008FEMLL,AlougesJaisson06} this  orthogonality condition is used  to construct a discretization method for the Landau-Lifshitz-Gilbert equation. In \cite{KovacsLuebich} a convergence analysis of this method is presented. In \cite{ABS23} this orthogonality condition is used to derive a discretization method for fractional harmonic maps. In that paper, however, standard finite element spaces are used, whereas we propose a spectral approach below.

We define, for given $u \in  L^2(\T, \mathbb{R}^2)$, the tangent space
\begin{align*}
	T_{\mathrm{per}}(u) = \{v \in L^2(\T,\mathbb{R}^2): v \cdot u = 0 \text{ a.e.}\}.
\end{align*}
 Motivated by the orthogonality condition discussed above we introduce the following variational formulation: Find  a time derivative $\partial_t u(t,\cdot)\in T_{\mathrm{per}}(u(t,\cdot))$  such that for  all $t \in [0,T]$:
\begin{align}
	\left(\partial_t u ,v\right)_{L^2} + \left( (-\Delta)^{\frac{1}{2}}u,v \right)_{L^2} = 0 \quad \text{for all}~~v \in T_{\mathrm{per}}(u(t,\cdot)). \label{eq:HHMHF_Tangent_VarForm}
\end{align}
For a \emph{spectral} Galerkin type discretization of this variational problem we introduce  the finite dimensional space 
\begin{align*}
	V_{2k+1} &:= 
	  \mathrm{span} \left\{ 1,\cos(\ell \cdot),\sin(\ell \cdot)\,|\, 1 \leq \ell \leq k\,\right\} \ \quad k \in \mathbb{N},
\end{align*}
and the corresponding finite dimensional tangent space
\begin{align*}
	T_{k}(u) := \left\{ v \in V_{2k+1}^2: u\cdot v = 0 ~~\text{a.e.}\right\}, \quad u \in  L^2(\T, \mathbb{R}^2).
\end{align*}
Recall that $h$ denotes the time  step with $hM=T$ for some $M\in\mathbb{N}$. We use the Euler method to approximate the time derivative
\begin{align*}
	\partial_t u(t^{n+1}, \cdot) \approx  \frac{u^{n+1} - u^n}{h} =: \Dot{u}^{n+1}.
\end{align*}
Note that for given $\Dot{u}^{n+1}$ we determine $u^{n+1}$ using $u^{n+1}=u^{n}+ h \Dot{u}^{n+1}$.
We also define for $0 \neq u  \in V_{2k+1}^2$ the corresponding normalization
$
	\tilde{u} := \frac{u}{|u|},
$
which is well-defined a.e..
The space and time discretization of \eqref{eq:HHMHF_Tangent_VarForm} is as follows.  Given an initial condition $u^0$ with $|u^0|=1$ a.e. We denote its $L^2$-orthogonal projection on  $V_{2k+1}^2$ followed by a renormalization step by $\tilde u^0$. For $n= 0,1,\hdots,M-1$, find $\dot{u}^{n+1} \in T_{k}(\tilde{u}^n)$ such that
\begin{align*}
	\left(\dot{u}^{n+1},v\right)_{L^2} + h\left( (-\Delta)^{\frac{1}{2}}\dot{u}^{n+1},v\right)_{L^2} = -\left( (-\Delta)^{\frac{1}{2}}  u^n,v\right)_{L^2} \quad \text{for all}~~v \in T_{k}(\tilde{u}^n).
\end{align*}
 With respect to implementation of this discretization we note that a numerical evaluation of $(-\Delta)^{\frac{1}{2}}$ can be efficiently realized in the space $V_{2k+1}^2$, since this is  the Galerkin spectral space.  A basis of the \emph{tangent} space $T_{k}(\tilde{u}^n)$, however, is difficult to determine. This motivates the  use of a Lagrange multiplier $\sigma \in V_{2k+1}$ to treat the orthogonality constraint $ \tilde u^n \cdot \dot{u}^{n+1}  =0 $. For a compact representation we introduce the bilinear form $a(u,v):=(u,v)_{L^2}+ h\big( (-\Delta)^{\frac{1}{2}}u,v\big)_{L^2}$ and the trilinear form $b(u;v,\sigma):=(u\cdot v, \sigma)_{L^2}$. The discrete problem can be rewritten in the following saddle point formulation. Determine $(\dot{u}^{n+1}, \sigma) \in V_{2k+1}^2 \times V_{2k+1}$ such that
	\begin{align}
		a(\dot{u}^{n+1},v)  +b(\tilde u^n; v, \sigma) &= -\left( (-\Delta)^{\frac{1}{2}} u^n,v\right)_{L^2} ~ \text{for all}~v \in V_{2k+1}^2  \nonumber \\
		 b(\tilde u^n;\dot{u}^{n+1},w) &= 0 \quad \text{for all}~~w \in V_{2k+1}. \label{eq:HHMHF_tangential}
	\end{align}
The update is then given by
\begin{align}
	u^{n+1} = u^n+ h \Dot{u}^{n+1}. \label{eq:HHMHF_update}
\end{align}
This method is used for computing a reference solution, denoted by $u^{\text{ref2}}$, cf. Section~\ref{secReference}. 
The spectral basis allows  a very efficient implementation of this method.

\section*{Acknowledgements}
This work is funded by the Deutsche Forschungsgemeinschaft (DFG, German Research Foundation) -- project number \href{https://gepris.dfg.de/gepris/projekt/442047500}{442047500} -- through the Collaborative Research Center \href{https://sfb1481.rwth-aachen.de/}{``Sparsity and Singular Structures'' (SFB 1481)}.\\[2ex]

All mathematical arguments and steps presented in the manuscript were developed independently by the au-
thors, without using AI programs.  The authors take full responsibility for the content of the manuscript.

\bibliographystyle{plain}

\begin{thebibliography}{10}

\bibitem{Acosta2017}
Gabriel Acosta, Francisco Bersetche, and Juan Borthagaray.
\newblock {A short FE implementation for a 2d homogeneous Dirichlet problem of
  a Fractional Laplacian}.
\newblock {\em Computers {\&} Mathematics with Applications}, 74:784--816, 08
  2017.

\bibitem{Acosta2019}
Gabriel Acosta, Juan~Pablo Borthagaray, and Norbert Heuer.
\newblock {Finite element approximations of the nonhomogeneous fractional
  Dirichlet problem}.
\newblock {\em IMA Journal of Numerical Analysis}, 39(3):1471--1501, 07 2019.

\bibitem{ABRW25}
Georgios Akrivis, Sören Bartels, Michele Ruggeri, and Jilu Wang.
\newblock Projection-free approximation of flows of harmonic maps with
  quadratic constraint accuracy and variable step sizes.
\newblock {\em ESAIM: M2AN}, 60(2):633--655, 2026.

\bibitem{KovacsLuebich}
Georgios Akrivis, Michael Feischl, Bal\'{a}zs Kov\'{a}cs, and Christian Lubich.
\newblock Higher-order linearly implicit full discretization of the
  {Landau-Lifshitz-Gilbert} equation.
\newblock {\em Mathematics of Computation}, 90:995--1038, 2021.

\bibitem{Alouges2008FEMLL}
François Alouges.
\newblock A new finite element scheme for {Landau-Lifshitz} equations.
\newblock {\em Discrete and Continuous Dynamical Systems - S}, 1(2):187--196,
  2008.

\bibitem{AlougesJaisson06}
François Alouges and Pascal Jaisson.
\newblock {Convergence of a finite element discretization for {Landau-Lifshitz}
  equations in micromagnetism}.
\newblock {\em Mathematical Models and Methods in Applied Sciences},
  16(02):299–316, 2006.

\bibitem{RongSun2021}
Rong An and Weiwei Sun.
\newblock Analysis of backward {Euler projection FEM for the Landau–Lifshitz}
  equation.
\newblock {\em IMA Journal of Numerical Analysis}, 42(3):2336--2360, 05 2021.

\bibitem{ABS23}
Harbir Antil, Sören Bartels, and Armin Schikorra.
\newblock Approximation of fractional harmonic maps.
\newblock {\em IMA Journal of Numerical Analysis}, 43(3):1291--1323, 05 2023.

\bibitem{BarPro06}
S{\"o}ren Bartels and Andreas Prohl.
\newblock Convergence of an implicit finite element method for the
  {L}andau-{L}ifshitz-{G}ilbert equation.
\newblock {\em SIAM Journal on Numerical Analysis}, 44(4):1405--1419, 2006.

\bibitem{BartelsProhl2007}
Sören Bartels and Andreas Prohl.
\newblock Constraint preserving implicit finite element discretization of
  harmonic map flow into spheres.
\newblock {\em Mathematics of Computation}, 76(260):1847--1859, 2007.

\bibitem{BonitoOverview}
Andrea Bonito, Juan~P. Borthagaray, Ricardo~H. Nochetto, Enrique Otárola, and
  Abner~J. Salgado.
\newblock Numerical methods for fractional diffusion.
\newblock {\em Computing and Visualization in Science}, 19:19--46, 2018.

\bibitem{NochettoEtal2021}
Juan~Pablo Borthagaray, Dmitriy Leykekhman, and Ricardo~H. Nochetto.
\newblock {Local Energy Estimates for the Fractional Laplacian}.
\newblock {\em SIAM Journal on Numerical Analysis}, 59(4):1918--1947, 2021.

\bibitem{ES64}
James Eells and Joseph~H. Sampson.
\newblock Harmonic mappings of {R}iemannian manifolds.
\newblock {\em American Journal of Mathematics}, 86(1):109--160, 1964.

\bibitem{EhlerEtal2026}
Martin Ehler, Karlheinz Gr\"ochenig, and Andreas Klotz.
\newblock Quantitative estimates: how well does the {discrete Fourier}
  transform approximate the {Fourier} transform on $r$ ?
\newblock {\em SIAM Review}, 68(1):93--123, 2026.

\bibitem{Epstein2005}
Charles~L. Epstein.
\newblock How well does the finite {Fourier transform approximate the Fourier
  transform}?
\newblock {\em Communications on Pure and Applied Mathematics}, 58:1421--1435,
  2005.

\bibitem{EsedogluOtto2015}
Selim Esedo\u{g}lu and Felix Otto.
\newblock Threshold dynamics for networks with arbitrary surface tensions.
\newblock {\em Communications on Pure and Applied Mathematics}, 68(5):808--864,
  2015.

\bibitem{Gui22}
Xinping Gui, Buyang Li, and Jilu Wang.
\newblock Convergence of renormalized finite element methods for heat flow of
  harmonic maps.
\newblock {\em SIAM Journal on Numerical Analysis}, 60(1):312–338, 2022.

\bibitem{Hofreither2020}
Clemens Hofreither.
\newblock A unified view of some numerical methods for fractional diffusion.
\newblock {\em Computers {\&} Mathematics with Applications}, 80(2):332--350,
  2020.

\bibitem{KoMe25}
Kilian Koch and Christof Melcher.
\newblock Well-posedness of half-harmonic map heat flows for rough initial
  data, 2025.
\newblock Preprint, arXiv:2504.06933.

\bibitem{KMS26}
Kilian Koch, Christof Melcher, and Endre S{\"u}li.
\newblock Thresholding scheme for the half-harmonic map heat flow, 2026.
\newblock Preprint, arXiv:2609.25912.

\bibitem{LauxOt}
Tim Laux and Felix Otto.
\newblock Convergence of the thresholding scheme for multi-phase mean-curvature
  flow.
\newblock {\em Calculus of Variations and Partial Differential Equations},
  55(5):Art.~129, 74 pp., 2016.

\bibitem{LauxYip2019}
Tim Laux and Nung~Kwan Yip.
\newblock Analysis of diffusion generated motion for mean curvature flow in
  codimension two: A gradient-flow approach.
\newblock {\em Archive for Rational Mechanics and Analysis}, 232(2):1113--1163,
  2019.

\bibitem{MeSa17}
Christof Melcher and Zisis~N. Sakellaris.
\newblock Global dissipative half-harmonic flows into spheres: small data in
  critical {S}obolev spaces.
\newblock {\em Communications in Partial Differential Equations},
  44(5):397--415, 2019.

\bibitem{MBO1992}
Barry Merriman, James~K. Bence, and Stanley~J. Osher.
\newblock Diffusion generated motion by mean curvature.
\newblock In Jean~E. Taylor, editor, {\em Computational Crystal Growers
  Workshop}, pages 73--83, Providence, RI, 1992. American Mathematical Society.
\newblock Also available as UCLA CAM Report 92-18, April 1992.

\bibitem{NguyenHHMHFCode}
Nam~Anh Nguyen.
\newblock {Solver for one-dimensional periodic Half-harmonic Map Heat Flow
  using Spectral and Thresholding Methods}, 2026.
\newblock Zenodo. \url{https://doi.org/10.5281/zenodo.17472861}.

\bibitem{NguyenReusken}
Nam~Anh Nguyen and Arnold Reusken.
\newblock A comparative study of finite element methods for a class of harmonic
  map heat flow problems.
\newblock {\em arXiv: 2508.20590}, 2025.

\bibitem{OsWa20}
Braxton Osting and Dong Wang.
\newblock A diffusion generated method for orthogonal matrix-valued fields.
\newblock {\em Mathematics of Computation}, 89(322):515--550, 2020.

\bibitem{prohl2001}
Andreas Prohl.
\newblock {\em {Computational Micromagnetism}}.
\newblock Vieweg+Teubner Verlag Wiesbaden, 2001.

\bibitem{SSW17}
Armin Schikorra, Yannick Sire, and Changyou Wang.
\newblock Weak solutions of geometric flows associated to integro-differential
  harmonic maps.
\newblock {\em Manuscripta Mathematica}, 153(3--4):389--402, 2017.

\bibitem{SWZ21}
Yannick Sire, Juncheng Wei, and Youquan Zheng.
\newblock Infinite time blow-up for half-harmonic map flow from {$\mathbb{R}$}
  into {$\mathbb{S}^1$}.
\newblock {\em American Journal of Mathematics}, 143(4):1261--1335, 2021.

\bibitem{Str24}
Michael Struwe.
\newblock Plateau flow or the heat flow for half-harmonic maps.
\newblock {\em Analysis \& PDE}, 17(4):1397--1438, 2024.

\bibitem{Wettstein2023}
Jerome~D. Wettstein.
\newblock Half-harmonic gradient flow: Aspects of a non-local geometric {PDE}.
\newblock {\em Mathematics in Engineering}, 5(3):1--38, 2023.

\bibitem{Wri}
Christopher Wright.
\newblock Uniqueness of weak solutions of the {P}lateau flow.
\newblock {\em Calculus of Variations and Partial Differential Equations},
  63(6):152, 2024.

\end{thebibliography}

\end{document}